\documentclass{aomart}
\usepackage[T1]{fontenc}
\usepackage{lmodern}
\usepackage{mathtools,amssymb,booktabs,array,tabularx,graphicx}
\usepackage{enumitem,needspace}
\usepackage{microtype}
\hypersetup{hidelinks,bookmarksdepth=2}
\fancypagestyle{firstpage}{\fancyhf{}\fancyfoot[C]{\footnotesize\thepage}}
\copyrightnote{}
\date{}
\numberwithin{equation}{section}
\newtheorem{theorem}{Theorem}[section]
\newtheorem{lemma}[theorem]{Lemma}
\newtheorem{proposition}[theorem]{Proposition}
\newtheorem{corollary}[theorem]{Corollary}
\theoremstyle{definition}

\newtheorem{remark}[theorem]{Remark}
\newcommand{\C}{\mathbb C}
\newcommand{\R}{\mathbb R}
\newcommand{\D}{\mathbb D}
\newcommand{\T}{\mathbb T}
\newcommand{\Hh}{\mathcal H_s}
\newcommand{\Acal}{\mathcal A}
\newcommand{\Bcal}{\mathcal B}
\newcommand{\norm}[1]{\left\|#1\right\|}

\newcommand{\inner}[2]{\left\langle #1,#2\right\rangle}
\newcommand{\e}{\mathrm e}
\newcommand{\im}{\operatorname{Im}}
\newcommand{\re}{\operatorname{Re}}

\newcommand{\id}{\mathrm I}
\newcommand{\rank}{\operatorname{rank}}

\title[Waldvogel's conjecture on the Whittaker constant]{A proof of Waldvogel's conjecture on the Whittaker constant}
\author[Tran Nam Trung]{Tran Nam Trung}
\address{VNU University of Engineering and Technology, Hanoi, Vietnam}
\email{tntrung@vnu.edu.vn}
\begin{document}

\begin{abstract}
We prove Waldvogel's conjecture on the Whittaker constant. This answers
Whittaker's question of 1935 about the least exponential type of a nonzero
entire function \(f\) for which every \(f^{(n)}\), \(n\ge0\), has a zero
in the closed unit disk. The minimum equals the least modulus of a zero
of the deformed exponential as its parameter ranges over the unit circle.
For some \(q\) on the unit circle this type is attained by a function
satisfying \(f^{(n)}(q^{-n})=0\) for all \(n\ge0\). The lower bound for arbitrary nodes uses
a computer-assisted estimate for products of two integration operators.
We also give a direct proof for zeros in small tangent disks along a
minimizing rotation and determine the sharp rate of convergence of a formula for
the constant involving reliability polynomials.
\end{abstract}
\maketitle
\vspace{-0.8\baselineskip}
\tableofcontents

\section{Introduction}\label{sec:intro}

\subsection{Whittaker's question}
Let \(z_0,z_1,\ldots\) be points of the closed unit disk. For which
values of \(t\) do the data
\[
                     f(z_0),\quad f'(z_1),\quad f''(z_2),\quad\ldots
\]
determine an entire function of exponential type less than \(t\), for
every choice of the points? By taking differences, it suffices to consider
functions for which all the data vanish.

Write \(\D=\{z:|z|<1\}\) and \(\T=\partial\D\). The exponential type
of a nonzero entire function is
\[
 \tau(f)=\limsup_{R\to\infty}\frac{1}{R}\log\max_{|z|=R}|f(z)|.
\]
The largest such \(t\) is the Whittaker constant
\begin{equation}\label{eq:Wdef}
 W=\inf\{\tau(f): f\not\equiv0\text{ entire},\
         (\forall n\ge0)(\exists z_n\in\overline\D)\ f^{(n)}(z_n)=0\}.
\end{equation}
Whittaker's original question concerned the derivatives of positive
order and asked when \(f\) must be constant. Subtracting \(f(0)\) from
a nonconstant example gives a zero at the origin and preserves its
exponential type and its positive-order derivatives. Whittaker recorded
Takenaka's lower bound \(\log 2\) and a trigonometric example giving
the upper bound \(\pi/4\) \cite[Ch.~III, \S8, pp.~44--45]{Whittaker1935}.

For \(|q|\le1\) write \(F_q\) for the deformed exponential. We denote by
\(W_0\) its least zero modulus for parameters on \(\T\). Thus
\begin{equation}\label{eq:F}
 F_q(z)=\sum_{k=0}^{\infty}q^{\binom{k}{2}}\frac{z^k}{k!},
 \qquad W_0=\min\{|a|:q\in\T,\ F_q(a)=0\}.
\end{equation}
Here \(q^0=1\). The minimum exists. Indeed, \(F_{-1}(z)=\cos z+\sin z\)
has a zero at \(-\pi/4\), and the zero set in
\(\T\times\{|z|\le\pi/4\}\) is compact.

\begin{theorem}[Waldvogel's conjecture]\label{thm:main}
The Whittaker constant satisfies \(W=W_0\).
\end{theorem}

The common value is \(0.73775075747822433247\ldots\)
(Lemma~\ref{lem:root}). Uniqueness holds below this type. At this type,
uniqueness fails even for nodes on a single rotation orbit.

\subsection{The rotation example}
Take \(q\in\T\) and a zero \(a\) of \(F_q\). Put \(f(z)=F_q(az)\).
The identity \(F_q'(z)=F_q(qz)\) gives
\[
             f^{(n)}(q^{-n})=a^n q^{\binom n2}F_q(a)=0
             \qquad(n\ge0).
\]
The defining series gives \(|f(z)|\le\exp(|a|\,|z|)\). On the other
hand \(|f^{(n)}(0)|=|a|^n\), so Cauchy's estimate and Stirling's formula
give \(\tau(f)\ge|a|\). Taking a minimizing pair in \eqref{eq:F} proves
\begin{equation}\label{eq:upper}
                              W\le W_0.
\end{equation}
Macintyre used this family to bound \(W\) \cite{Macintyre1947} and
proved a sharp interpolation theorem for a prescribed rotation
\cite[Theorem~I]{Macintyre1953}. In 1983 Waldvogel computed \(W_0\)
to 60 decimal places and conjectured equality in \eqref{eq:upper}
\cite[pp.~4--5]{Waldvogel1983}. His later work treats zero-free disks
for one-parameter families \cite{Waldvogel1987}. Oskolkov recorded the
bounds \(0.736252<W<0.737756\) \cite[p.~126]{Oskolkov1994}.
Finch discusses the numerical estimates \cite[\S7.3]{Finch2003,Finch2015}.

\subsection{The lower bound}
If \(f^{(n)}(z_n)=0\), integration from \(z_n\) recovers \(f^{(n)}\)
from \(f^{(n+1)}\). For nodes on \(\T\), a rotation brings the lower
limit to \(1\). This gives the operators
\[
        A_r(q)g(z)=r\int_1^z g(qw)\,dw,\qquad r>0,\quad q\in\T,
\]
on a Hilbert space \(\Hh\) of functions vanishing at \(1\), defined in
Section~\ref{sec:operator}. Two facts about these operators suffice for
the lower bound. Our presentation follows, on a much smaller scale,
the order of exposition used by Hales in his computer-assisted proof
of the Kepler conjecture \cite[\S1.3]{Hales2005}: we first state the
analytic reduction and the certificate, and then establish them.

\begin{enumerate}[label=\textup{(\roman*)},leftmargin=*,topsep=3pt,itemsep=2pt]
\item If there is a common quadratic norm, equivalent to the given norm
on \(\Hh\), in which every product \(A_r(q_2)A_r(q_1)\) has norm at
most one, then \(r\le W\) (Proposition~\ref{prop:criterion}).
\item Such a norm exists at \(r=|a_*|\) for a pair \((q_*,a_*)\)
with \(q_*\in\T\) and \(F_{q_*}(a_*)=0\)
(Theorem~\ref{thm:certificate}).
\end{enumerate}

\begin{proof}[Proof of Theorem~\ref{thm:main}]
The definition of \(W_0\) gives \(W_0\le |a_*|\). Applying
\textup{(i)} at the radius in \textup{(ii)} and using the rotation
example \eqref{eq:upper}, we obtain
\[
                         W_0\le |a_*|\le W\le W_0.\qedhere
\]
\end{proof}

Section~\ref{sec:operator} proves \textup{(i)}, including the passage
from boundary nodes to arbitrary nodes in the disk. The computer is
used in the proof of \textup{(ii)}. We locate a stationary zero, construct the
quadratic form, and bound the infinite tail
(Sections~\ref{sec:root}--\ref{sec:tail}). A Taylor estimate near
the two equality points and interpolation on the remaining rectangles
complete the proof (Sections~\ref{sec:contact} and~\ref{sec:global}).
Appendix~\ref{sec:repro} gives the exact arithmetic checks. The
computational supplement \cite{Trung} contains the complete Python source
code for all verification programs, the integer input matrix
$P_{\rm num}$ (\texttt{Pnum}), and the documentation and computational
output needed to reproduce the computer-assisted parts of the proof.

\subsection{Related results}
For general nodes, the interpolation problem goes back to Gontcharoff
\cite{Gontcharoff1930}. Evgrafov characterized \(W\) by extremal
interpolation polynomials \cite{Evgrafov1954}, and Buckholtz gave
bounds at each degree \cite{Buckholtz1970,Shaw1971}. We use these bounds
in Section~\ref{sec:cycles}. Buckholtz and Frank studied related constants
\cite{BuckholtzFrank1971}. For the variable node bounds considered by
Popov, the convergence and uniqueness thresholds both equal \(W\)
\cite[pp.~251--252, (9)--(13)]{Popov2002}.

Sections~\ref{sec:tangent} and~\ref{sec:cycles} give an analytic
approach to the lower bound. For a minimizing rotation, the sharp threshold persists
when each node can move independently in a small disk tangent to \(\T\).
For arbitrary nodes we obtain a criterion in terms of finite cycles.
A direct proof of the required concentration of their phases remains open.

Sections~\ref{sec:integer} and~\ref{sec:reliability} give formulas for
\(W\). Two approximations formed from ratios of consecutive terms of
integer sequences have the same first-order error, \(W/(4n)\).
For a third approximation, obtained by maximizing a reliability
polynomial on \(\T\), the second zero of \(F_{q_*}\) gives the sharp
exponential rate.

\section{From derivative zeros to products of operators}\label{sec:operator}

\subsection{The operators and the quadratic norm}
Write \(T_bg(z)=\int_b^z g(w)\,dw\) and \(R_q g(z)=g(qz)\). Fix
\(s=9/5\). The Hilbert space \(\Hh\) consists of the series
\(f=\sum_{j\ge1}x_je_j\) with \((x_j)\in\ell^2\), where
\begin{equation}\label{eq:basis}
                 e_j(z)=\frac{z^j-1}{s^{j-1}},
                 \qquad \|f\|=\|(x_j)\|_2 .
\end{equation}
The series converges locally uniformly on \(|z|<s\) and vanishes at
\(1\). Cauchy--Schwarz gives
\(|f(z)|\le2(1-s^{-2})^{-1/2}\|f\|\) on the closed unit disk.

At a fixed radius \(r>0\), abbreviate \(A_r(q)=rT_1R_q\) by \(A(q)\).
Column \(j\) has two nonzero entries. Integration of \(e_j(qz)\) gives
\begin{equation}\label{eq:A}
             A(q)_{1j}=-rs^{1-j},\qquad
             A(q)_{j+1,j}=\frac{rsq^j}{j+1}.
\end{equation}
The first row defines a rank-one operator. The remaining entries define
a weighted shift. Adding their norms gives
\begin{equation}\label{eq:Abound}
             \|A(q)\|\le\frac r{\sqrt{1-s^{-2}}}+\frac{rs}{2}.
\end{equation}
The bound is less than \(1.65\) when \(r<0.738\).

For self-adjoint operators write \(P\succeq Q\) if
\(\langle(P-Q)x,x\rangle\ge0\) for all \(x\).
A bounded self-adjoint \(P\) is coercive if \(P\succeq\eta I\) for some
\(\eta>0\). It then defines the equivalent norm
\(\|x\|_P=(x^*Px)^{1/2}\). For background on common norms and
Lyapunov inequalities, see \cite{RotaStrang1960,Boyd1994,Ahmadi2014}.

\begin{theorem}[Two-step Lyapunov certificate, computer-assisted]\label{thm:certificate}
There exist \(q_*\in\T\), a simple zero \(a_*\) of \(F_{q_*}\) with
\(r=|a_*|\) in the interval \eqref{eq:digits}, and a real symmetric
bounded coercive operator \(P\) on \(\Hh\) such that
\begin{equation}\label{eq:intro-lyap}
 C(q_1,q_2)^*P C(q_1,q_2)\preceq P,\qquad
 C(q_1,q_2)=A(q_2)A(q_1),\quad q_1,q_2\in\T.
\end{equation}
The defect \(E=P-C^*PC\) is coercive except at \((q_*,q_*)\) and
\((\overline q_*,\overline q_*)\). At those two pairs its kernels are
\(\C v\) and \(\C\overline v\), respectively, where
\(v(z)=F_{q_*}(a_*z)\) and conjugation is taken in the coordinate basis.
\end{theorem}

For the lower bound on \(W\), it suffices to prove the inequality in
\eqref{eq:intro-lyap}. The description of the kernels will identify
all the minimizing pairs in Corollary~\ref{cor:minimizers}.

\subsection{The lower bound from the operator inequality}
\begin{proposition}\label{prop:criterion}
If \eqref{eq:intro-lyap} holds for a bounded coercive \(P\) and some
\(r>0\), then \(W\ge r\).
\end{proposition}

\begin{proof}
Group an arbitrary product into consecutive pairs. Each pair has
\(P\)-norm at most one. For a product of odd length, \eqref{eq:Abound}
bounds the remaining factor uniformly in \(q\). Equivalence of the two
norms gives
\begin{equation}\label{eq:words}
 \sup_{m\ge1,\ q_1,\ldots,q_m\in\T}\|A(q_1)\cdots A(q_m)\|<\infty .
\end{equation}

Suppose a nonzero entire function \(f\) satisfies the zero conditions in \eqref{eq:Wdef}
and has type less than \(r\). Choose \(0<t_0<t_1<r\) with
\(\tau(f)<t_0\), so that \(|f(z)|\le C\exp(t_0|z|)\). Fix \(R_0>s\).
For \(|z|\le R_0\) and \(n\ge1\), Cauchy's estimate on the circle of
radius \(n/t_0\) about \(z\), followed by Stirling's inequality, gives
\[
 |f^{(n)}(z)|\le C\e^{t_0R_0}n!\e^n(t_0/n)^n\le C_{R_0}t_1^n.
\]
Successive integrations from the prescribed zeros give
\begin{equation}\label{eq:iterintegral}
                     f=T_{z_0}\cdots T_{z_{n-1}}f^{(n)}.
\end{equation}

First take arbitrary lower limits \(b_0,\ldots,b_{n-1}\in\T\).
The identity \(T_b=bR_{b^{-1}}T_1R_b\) gives
\begin{equation}\label{eq:rotation}
 r^n T_{b_0}\cdots T_{b_{n-1}}
 =\Big(\prod_{j=0}^{n-1}b_j\Big)R_{b_0^{-1}}
 A(b_0/b_1)\cdots A(b_{n-2}/b_{n-1})A(b_{n-1}).
\end{equation}
The rightmost factor acts on \(f^{(n)}\), which need not vanish at \(1\).
For an entire input it gives an element of \(\Hh\) whose norm is at most
a constant times the supremum of the input on \(|z|\le R_0\), uniformly
in \(b_{n-1}\). Indeed, fix \(s<R_1<R_0\). The integral is bounded on
\(|z|\le R_1\) by a fixed multiple of the supremum norm and vanishes
at \(1\). Cauchy's estimate on \(|z|=R_1\) bounds its \(j\)-th
coordinate in \eqref{eq:basis} by that multiple times \((s/R_1)^j\).

All remaining \(A\)-factors act on \(\Hh\). Evaluation on the unit
disk is bounded, and the final rotation preserves the disk. Applying
\eqref{eq:words} and the derivative estimate gives
\begin{equation}\label{eq:boundboundary}
 \sup_{|z|\le1}|(T_{b_0}\cdots T_{b_{n-1}}f^{(n)})(z)|
                         \le C(t_1/r)^n .
\end{equation}
For fixed \(z\) and \(f^{(n)}\) the iterated integral is entire in
each lower limit. The maximum-modulus principle in each variable
extends \eqref{eq:boundboundary} to all \(|b_j|\le1\). Now put
\(b_j=z_j\) and use \eqref{eq:iterintegral}. Letting \(n\to\infty\)
gives \(f=0\) on the unit disk, a contradiction.
\end{proof}

The use of pairs in Theorem~\ref{thm:certificate} is necessary for
the chosen norm. For \(q=1\) and \(x=e_1+e_2\), the first three rows
of \(P\) give
\begin{equation}\label{eq:one-step-example}
 -90\cdot10^{-6}<\|x\|_P^2-\|A(1)x\|_P^2<-89\cdot10^{-6}.
\end{equation}
The subsection ``Testing one factor'' in \cite{Trung} gives the
rational bounds for this example.

\section{Locating a stationary zero}\label{sec:root}
We first certify a simple zero with stationary modulus. We will use
the operator inequality to show that its modulus is the least possible. Waldvogel gives the
critical-point equations for a simple-zero branch in
\cite[pp.~209--210, equations (4)--(5)]{Waldvogel1987}. We use the rational
parameter
\[
 q(t)=\frac{1-t^2+2it}{1+t^2},\qquad t\in\R.
\]
For $a=x+iy$ and $q=q(t)$, put
\begin{equation}\label{eq:stationary}
 D=aF_q'(a),\qquad D_2=a^2F_q''(a),\qquad
 \mathcal F(x,y,t)=\begin{pmatrix}\re F_q(a)\\\im F_q(a)\\\im(D_2\overline D)\end{pmatrix}.
\end{equation}
Termwise differentiation of \eqref{eq:F} gives
\begin{equation}\label{eq:pantograph}
 F_q'(z)=F_q(qz),\qquad F_q^{(n)}(z)=q^{\binom n2}F_q(q^nz).
\end{equation}
For $q=\e^{i\theta}$ the same series gives
$\partial_\theta F_q(z)=\tfrac i2 z^2F_q''(z)$. Every fixed angular
derivative converges uniformly on bounded $z$-sets, by the factorial
in the denominator. Along a branch of simple zeros $a(\theta)$ we obtain
\begin{equation}\label{eq:stationaryderiv}
 \frac{a'(\theta)}{a(\theta)}=-\frac i2\frac{D_2}{D}.
\end{equation}
For $D\ne0$, its real part vanishes exactly when
$\im(D_2\overline D)=0$. Thus the third equation in
\eqref{eq:stationary} expresses $(\log|a(\theta)|)'=0$.
The interval tests below are implemented in
Listing~1 in \cite{Trung};
Appendix~\ref{sec:repro} describes their arithmetic.

\begin{lemma}[Stationary pair]\label{lem:root}
There is a unique solution of $\mathcal F=0$ in the closed infinity-norm box of radius $\rho=10^{-27}$ around the rational center
\begin{equation}\label{eq:center}
\begin{split}
 x_0&=-0.7330525232968298034688711878560226348,\\
 y_0&=-0.0831274819048705099636035468215880028,\\
 t_0&= 2.5466399473285619121085138437347335714.
\end{split}
\end{equation}
Write $(x_*,y_*,t_*)$ for this solution. At $q_*=q(t_*)$ and
$a_*=x_*+iy_*$ we have $|D|>1.30$ and
\begin{equation}\label{eq:digits}
 0.7377507574782243324733177<r=|a_*|<0.7377507574782243324733181.
\end{equation}
\end{lemma}
\begin{proof}
Let $f_n=q^{\binom n2}a^n/n!$ and $R=0.738$.
For $|q|=1$, $|a|\le R$, $p\ge0$ and $k\ge1$, we have
\begin{equation}\label{eq:tailfac}
 \sum_{n\ge k}n^p|f_n|\le
 \frac{k^pR^k/k!}{1-\dfrac R{k+1}\left(\dfrac{k+1}{k}\right)^p}
\end{equation}
whenever the denominator is positive: the successive ratios decrease,
so a geometric series bounds the tail. On the box, interval arithmetic
gives $0.7<|a|<R$. The $x$, $y$ and $t$ derivatives of
$f_n$ are $nf_n/a$, $inf_n/a$ and $in(n-1)f_n/(1+t^2)$, respectively.
We sum through $n=44$. Formula~\eqref{eq:tailfac} bounds each remaining
tail in $\mathcal F$ and its Jacobian, with at most two extra powers of
$n$ and a factor $1/0.7$ for division by $a$.

At the center $u_0=(x_0,y_0,t_0)$ take the midpoint of each Jacobian
entry and invert the resulting rational matrix by exact row operations.
Let $B$ be its inverse, $\mathcal Q$ the closed box, and
$\mathcal T(u)=u-B\mathcal F(u)$. The program verifies
\begin{equation}\label{eq:contraction}
 \eta\ge \norm{B\mathcal F(u_0)}_\infty,\quad
 L\ge\sup_{u\in\mathcal Q}\norm{\id-BD\mathcal F(u)}_\infty,\quad
 L<10^{-20},\quad \eta+\rho L<\rho.
\end{equation}
The matrix norm is the maximum absolute row sum. The bounds are about
$9.8899\times10^{-36}$ for $\eta$ and $1.5312\times10^{-24}$ for $L$.
The mean value inequality gives Lipschitz constant at most $L$ on
$\mathcal Q$ and
$\|\mathcal T(u)-u_0\|_\infty\le L\rho+\eta<\rho$ for $u\in\mathcal Q$.
The contraction mapping theorem gives a unique fixed point in the box.
Invertibility of $B$ identifies fixed points with zeros of
$\mathcal F$. The interval bounds also give $|D|>1.30$ and
\eqref{eq:digits}. The real implicit function theorem gives the
simple-zero branch, and \eqref{eq:stationaryderiv} gives stationarity.
\end{proof}

\section{A quadratic norm with prescribed equality}\label{sec:metric}
\subsection{The eigenfunction and the equality condition}
Set $r=|a_*|$ and $R=0.738$. Let
\begin{equation}\label{eq:v}
 v(z)=F_{q_*}(a_*z),\qquad B_0=a_*T_1R_{q_*},\qquad C_0=a_*T_0R_{q_*}.
\end{equation}
The identity $v'=a_*R_{q_*}v$ from \eqref{eq:pantograph}, together
with $v(1)=0$, gives $B_0v=v$. Put $f_j=q_*^{\binom j2}a_*^j/j!$.
The coordinates in \eqref{eq:basis} are $v_j=s^{j-1}f_j$. They are
square summable and give constant term $-\sum_{j\ge1}f_j=1$.

Put $\lambda=r/a_*$ and $C_*=A(q_*)^2$. Then $|\lambda|=1$,
$A(q_*)v=\lambda v$ and $C_*v=\lambda^2v$. The quadratic form
of $P-C_*^*PC_*$ therefore vanishes on $v$ for any choice of metric
$P$. If the defect is nonnegative, it must annihilate $v$, so
\[
 C_*^*Pv=\overline\lambda^{\,2}Pv.
\]
We meet this condition by constructing a functional $\ell$ with
$\ell B_0=\ell$ and $\ell(v)=1$. Then $A(q_*)=\lambda B_0$ gives
$\ell A(q_*)=\lambda\ell$, so $\ell^*$ lies in the required
eigenspace. We impose $Pv=c\ell^*$ with $c>0$ to obtain
$(A(q_*)^2)^*PA(q_*)^2v=Pv$ and $v^*Pv=c$.

\begin{lemma}\label{lem:left}
Evaluate $D$ at $(q_*,a_*)$ and put
\begin{equation}\label{eq:ellmon}
 L_j=\frac1D\sum_{k\ge1}\frac{j!a_*^kq_*^{kj+\binom k2}}{(j+k)!}\quad(j\ge0).
\end{equation}
The coordinate row $\ell_j=s^{1-j}(L_j-L_0)$ defines a continuous functional on $\Hh$ with $\ell(v)=1$ and $\ell B_0=\ell$.
\end{lemma}
\begin{proof}
Iterating $C_0$ on a monomial gives
\[ C_0^kz^j=a_*^kq_*^{kj+\binom k2}\frac{j!}{(j+k)!}z^{j+k}. \]
Thus $L_j=D^{-1}\sum_{k\ge1}(C_0^kz^j)(1)$.
In particular $L_0=-1/D$ because $F_{q_*}(a_*)=0$.
For $j\ge1$, bounding the successive ratios in modulus by $R/(j+1)$
gives
\begin{equation}\label{eq:Lbound}
 |L_0|<0.77,\qquad |L_j|\le\frac{R}{1.30(j+1-R)}<0.77\quad(j\ge1).
\end{equation}
Thus $|\ell_j|<1.54s^{1-j}$, which proves continuity on $\Hh$.

Define $L$ on all polynomials by
$L(g)=D^{-1}\sum_{k\ge1}(C_0^kg)(1)$. On the basis vector $e_j$
it has value $s^{1-j}(L_j-L_0)=\ell_j$. Since
$L(C_0g)=L(g)-(C_0g)(1)/D$, $L(1)=-1/D$, and
$B_0g=C_0g-(C_0g)(1)$, we get $L(B_0g)=L(g)$.
Polynomials vanishing at $1$ are dense in $\Hh$, hence $\ell B_0=\ell$.

Finally $\sum_{j\ge1}f_j=-1$, so the coordinate row gives
$\ell(v)=\sum_{j\ge1}f_j(L_j-L_0)=\sum_{j\ge0}f_j L_j$.
Since $f_jz^j=C_0^j1$, we obtain
\[
 \ell(v)=\frac1D\sum_{j\ge0}\sum_{k\ge1}(C_0^{k+j}1)(1)
 =\frac1D\sum_{n\ge1}nf_n=1.
\]
The rearrangement is justified by $\sum_{n\ge1}nR^n/n!<\infty$.
\end{proof}

\subsection{The finite-rank correction}
Write $U=(\re v,\im v)$ and $Y=(\re\ell^*,\im\ell^*)$. For a real
operator $P$ the condition $Pv=c\ell^*$ is equivalent to $PU=cY$, so
it also specifies the action on $\overline v$. The identity
$\ell(v)=1$ makes $S_0=U^TY$ symmetric with trace one.
Starting from a bounded coercive real symmetric $P_0$, put
$X=P_0U$ and $M_0=U^TX$.

\begin{lemma}[Metric lifting]\label{lem:lifting}
If $M_0$ and $S_0$ are positive definite and $c>0$, the real symmetric operator
\begin{equation}\label{eq:P}
 P=P_0-XM_0^{-1}X^T+cYS_0^{-1}Y^T
\end{equation}
is bounded and coercive on the complex Hilbert space $\Hh$, and satisfies $PU=cY$.
\end{lemma}
\begin{proof}
Since $X^TU=M_0$ and $Y^TU=S_0$, multiplying \eqref{eq:P} by
$U$ gives $PU=X-X+cY=cY$. To prove positivity, let $\Pi$ be the
orthogonal projection onto the range of $P_0^{1/2}U$. The first two
terms of \eqref{eq:P} have sum
$P_0^{1/2}(\id-\Pi)P_0^{1/2}$. Its kernel is $\operatorname{im}U$.
The last term is also nonnegative. On a nonzero vector $Uu$ with
$u\in\C^2$, its quadratic form is $c\,u^*S_0u>0$. Thus $P$ is
positive definite. Now
\[
 Q=P_0^{-1/2}PP_0^{-1/2}=\id+F,
 \qquad F=F^*,\quad \rank F\le4.
\]
The two rank-two corrections in \eqref{eq:P} give the rank bound.
On the finite-dimensional range of $F$, positivity of $Q$ gives a
positive lower bound. On its orthogonal complement, $Q$ is the
identity. Hence $Q\succeq\mu\id$ for some $\mu>0$,
so $P\succeq\mu P_0$ is coercive.
\end{proof}

\subsection{The matrix and its tail estimates}\label{sec:metricbounds}
In \eqref{eq:P} we choose
\begin{equation}\label{eq:P0}
 \begin{aligned}
 P_0&=P_{12}\oplus h\id,\qquad P_{12}=10^{-16}P_{\rm num},\\
 h&=0.01,\qquad c=0.00327146976033415.
 \end{aligned}
\end{equation}
Listing~1 in \cite{Trung} contains the integer
matrix $P_{\rm num}$ (Appendix~\ref{sec:seed}).
Exact elimination proves $P_{12}\succ0$, so \eqref{eq:P0} defines a
bounded coercive $P_0$. For the remaining metric conditions, set $N=64$
and enclose $v_j$ and $\ell_j$ for $j\le N+2$.
The program sums \eqref{eq:ellmon} through $k=40$ and bounds the rest by
\eqref{eq:tailfac},
using $j!/(j+k)!\le1/k!$. The remaining coordinates satisfy
\begin{equation}\label{eq:vtail}
 |v_j|\le (Rs)^j/(s j!),\qquad |\ell_j|\le 1.54s^{1-j}.
\end{equation}
Since $P_0=h\id$ beyond coordinate 12, the error in each entry of
$M_0$ is at most $h\sum_{j>N+2}|v_j|^2$. For $S_0$ the corresponding
bound is $\sum_{j>N+2}|v_j|\,|\ell_j|$. Both errors are less than
$10^{-35}$ by \eqref{eq:vtail}. Including them, the interval tests give
positive first diagonal entries and
\[
 \det S_0>\frac{39}{1000},\qquad \det M_0>4\times10^{-7}.
\]
Both matrices are therefore positive definite, and
Lemma~\ref{lem:lifting} gives the required coercive $P$.
For the tail estimates, bound $K=P-h\id$ using the weights
\begin{equation}\label{eq:w}
 w_j=\begin{cases}1,&j\le12,\\s^{1-j},&j>12.\end{cases}
\end{equation}
For $i,j\ge1$ and $k,l\in\{1,2\}$ the bounds are
\begin{align}\label{eq:envelopeinputs}
 |X_{jk}|&<0.004w_j,& |Y_{jk}|&<1.54w_j,\\
 |(M_0^{-1})_{kl}|&<7500,& |(S_0^{-1})_{kl}|&<25,\notag\\
 |(P_0-h\id)_{ij}|&<0.18 w_iw_j.\notag
\end{align}
Interval arithmetic checks the inverse matrices, the first twelve rows
and columns of $P_0-h\id$, and the first $N+2$ rows of $X$ and $Y$.
For $j>N+2$, dividing the
bound on $|X_{jk}|$ from \eqref{eq:vtail} by $w_j$ gives
$hR^js^{2(j-1)}/j!$, which decreases from its first omitted value.
The bound on $Y$ follows from \eqref{eq:Lbound}, and $P_0-h\id$ has
support in the first twelve coordinates. Each rank-two term of
\eqref{eq:P} contributes four products to a matrix entry. Hence
\begin{equation}\label{eq:Kbound}
 |K_{ij}|\le [0.18+4(0.004)^2\cdot7500+4c(1.54)^2\cdot25]w_iw_j
 <1.5w_iw_j.
\end{equation}
\section{Reduction to finite matrices}\label{sec:tail}
To reduce $C^*PC\preceq P$ to finite tests, we first bound the tail
uniformly away from zero. This leaves a Schur complement inequality
on the first $m=20$ coordinates. Let $C$ and $E$ be as in
Theorem~\ref{thm:certificate}, and let $\Pi_k$ project orthogonally
onto the first $k$ coordinates. Write
\[
 E=\begin{pmatrix}E_{\rm hh}&E_{\rm ht}\\E_{\rm ht}^*&E_{\rm tt}\end{pmatrix}
 \quad\text{on }\Pi_m\Hh\oplus(\id-\Pi_m)\Hh.
\]
The subscripts $\rm h$ and $\rm t$ denote these coordinates and the
tail. Here $E_{ij}$ is a scalar coordinate entry. Equation~\eqref{eq:A}
gives the following three nonzero entries in column $j$ of $C$.
\begin{equation}\label{eq:Ccolumns}
\begin{aligned}
 C_{1j}&=r^2s^{1-j}\left(1-\frac{q_1^j}{j+1}\right),\\
 C_{2j}&=-\frac{r^2s^{2-j}q_2}{2},\\
 C_{j+2,j}&=\frac{(rs)^2q_1^jq_2^{j+1}}{(j+1)(j+2)}.
\end{aligned}
\end{equation}

\subsection{A bound on the Fourier coefficients}
For a Laurent polynomial $g=\sum_\alpha g_\alpha q_1^{\alpha_1}q_2^{\alpha_2}$, set $\norm g_{\Acal}=\sum_\alpha|g_\alpha|$. This norm bounds $\sup_{\T^2}|g|$, is submultiplicative, and is unchanged by conjugation. Split $C$ into its first two rows $C_{\rm h}$ and its shift part $C_{\rm s}$. Their ranges are orthogonal, so $C^*C=C_{\rm h}^*C_{\rm h}+C_{\rm s}^*C_{\rm s}$, and $C_{\rm s}^*C_{\rm s}$ is diagonal. Set
\begin{equation}\label{eq:Dcal}
 \mathcal D_{jj}=h\left(1-\frac{(rs)^4}{(j+1)^2(j+2)^2}\right),\qquad J=E-\mathcal D.
\end{equation}
Thus $J=K-C^*KC-hC_{\rm h}^*C_{\rm h}$. We retain the diagonal $\mathcal D$ on the whole space.

\begin{lemma}[Fourier envelope]\label{lem:fourier}
For every $i,j\ge1$,
\begin{equation}\label{eq:fourierenvelope}
 \norm{J_{ij}}_{\Acal}\le10w_iw_j.
\end{equation}
Every Fourier mode in $J_{ij}$ has $\max(|\alpha_1|,|\alpha_2|)\le (i+2)(j+2)$.
\end{lemma}
\begin{proof}
For $r<R$, \eqref{eq:Ccolumns} and the inequalities $3R^2/2<0.82$, $R^2s/2<0.50$, $(Rs)^2/6<0.30$ give
\[
 \sum_k w_k\norm{C_{kj}}_{\Acal}\le(0.82+0.50+0.30)w_j=1.62w_j.
\]
Here $w_{j+2}\le w_j$ for the shift and $s^{1-j}\le w_j$ for the first two rows. By \eqref{eq:Kbound},
\[
 \norm{(C^*KC)_{ij}}_{\Acal}\le1.5(1.62)^2 w_iw_j,
 \qquad\norm{(C_{\rm h}^*C_{\rm h})_{ij}}_{\Acal}\le(0.82^2+0.50^2)w_iw_j.
\]
These estimates give \eqref{eq:fourierenvelope}, since $1.5[1+1.62^2]+h(0.82^2+0.50^2)<10$. Subtracting the monomial exponents in columns $i$ and $j$ of \eqref{eq:Ccolumns} gives the frequency bound. The sharper bound $\max(i+1,j+1)$ also holds.
\end{proof}

\subsection{Tail summation and the Schur complement}
Write $q_j=\e^{i\theta_j}$, and let $E_\beta$ denote the mixed angular derivative with multi-index $\beta=(\beta_1,\beta_2)$ and $p=|\beta|$. Each matrix unit has operator norm one, so summing the entry bounds in Lemma~\ref{lem:fourier} gives
\begin{equation}\label{eq:tailglobal}
 \sup_{\T^2}\norm{\partial^\beta(J-\Pi_NJ\Pi_N)}
 \le 20\Big(\sum_{i>N}(i+2)^p w_i\Big)
             \Big(\sum_{j\ge1}(j+2)^p w_j\Big).
\end{equation}
The bound includes both row and column tails and justifies termwise
differentiation of $J$ in operator norm. Since $\mathcal D$ is phase
independent, it also gives the norm derivatives of $E$. For $k>12$,
a geometric majorant gives, whenever the denominator is positive,
\begin{equation}\label{eq:geotail}
 \sum_{j\ge k}(j+2)^p w_j\le
 \frac{(k+2)^p s^{1-k}}{1-((k+3)/(k+2))^p/s}.
\end{equation}

The verifier computes Fourier coefficients through coordinate $N=64$ and tests positivity on the first $m$ coordinates. For $i,j\le N$ it uses
\begin{equation}\label{eq:sparse-defect}
 E_{ij}=P_{ij}-\sum_{k\in\{1,2,i+2\}}\sum_{l\in\{1,2,j+2\}}\overline{C_{ki}}P_{kl}C_{lj}.
\end{equation}
Outside the $m\times m$ block, subtract $\mathcal D$ and sum the
absolute Fourier coefficients with weights
$\max(|\alpha_1|,|\alpha_2|)^p$, counting each off-diagonal pair twice.
Adding \eqref{eq:tailglobal} at $N$ gives a bound $T_p$ for
$\|\partial^\beta(J-\Pi_mJ\Pi_m)\|$ when $|\beta|=p$.
Separate sums bound $\|E_{\rm ht}\|$ by $b$ and the correction to
$\mathcal D$ in $E_{\rm tt}$ by $b_{\rm t}$. The rational tests give
$b<5.554\times10^{-8}$, $b_{\rm t}<10^{-10}$, and
\begin{equation}\label{eq:tailpositive}
 E_{\rm tt}\succeq0.009\id
\end{equation}
on the complement, whose diagonal is at least $h[1-(Rs)^4/((m+2)^2(m+3)^2)]$. The same sums give
\begin{equation}\label{eq:tailnumbers}
 \begin{aligned}
 T_0&<1.12\cdot10^{-7},& T_1&<2.45\cdot10^{-7},\\
 T_2&<3.43\cdot10^{-6},& T_3&<7.83\cdot10^{-5}.
 \end{aligned}
\end{equation}

By \eqref{eq:tailpositive}, $E_{\rm tt}^{-1}$ exists and $\|E_{\rm tt}^{-1}\|\le1/0.009$. Completing the square shows that $E\succeq0$ if and only if $E_{\rm hh}-E_{\rm ht}E_{\rm tt}^{-1}E_{\rm ht}^*\succeq0$. Since $\|E_{\rm ht}\|\le b$, it suffices to prove on $\Pi_m\Hh$ that
\begin{equation}\label{eq:schur}
 E_{\rm hh}\succeq(b^2/0.009)\id_m.
\end{equation}
The rectangle test in Section~\ref{sec:global} verifies
\eqref{eq:schur} strictly on its accepted cells. At contact cells we
instead use Section~\ref{sec:contact}, retaining the exact null direction.

\subsection{Angular derivatives of the defect}
For $1\le|\beta|\le3$, define upper bounds $D_\beta,V_\beta,S_\beta$ for, respectively,
\begin{equation}\label{eq:derivative-norms}
 \sup_{\T^2}\norm{E_\beta},\qquad
 \sup_{\T^2}\norm{E_\beta v},\qquad
 \sup_{\T^2}|v^*E_\beta v|.
\end{equation}
Since $|v_j|=r^js^{j-1}/j!$, the squared moduli are bounded by a geometric series with first term $R^2$ and ratio $(Rs/2)^2$. Hence
\[
 \|v\|^2\le\frac{R^2}{1-(Rs/2)^2}<1.
\]
Let $F_\alpha$ be the Fourier coefficients of the first $m$ coordinates, and set $v_m=\Pi_m v$. For the three bounds in \eqref{eq:derivative-norms}, sum $\|F_\alpha\|_{\rm F}$, $\|F_\alpha v_m\|_2$, and $|v_m^*F_\alpha v_m|$, respectively, with weights $|\alpha_1|^{\beta_1}|\alpha_2|^{\beta_2}$. The Frobenius norm bounds the operator norm. Add $T_{|\beta|}$ to each sum, using $\|v\|<1$ and the vanishing angular derivatives of $\mathcal D$. The verifier encloses every Fourier coefficient, rounds square roots upwards, and adds $10^{-18}$ to the last two bounds.

\section{The defect at and near the equality points}\label{sec:contact}
At the two equality points, the defect has a nontrivial kernel, so we
treat their neighborhoods separately. We use the exact null vector
and a Taylor form on its complement.
\subsection{Exact equality and stationarity}
Write $q_i=q_*\e^{it_i}$, with $E_i=\partial_{t_i}E$ and $E_{ij}=\partial_{t_i}\partial_{t_j}E$ in this section. Lemmas~\ref{lem:left} and \ref{lem:lifting} give
\begin{equation}\label{eq:contact}
 E(0)v=0,\qquad v^*E_i(0)v=0\quad(i=1,2).
\end{equation}
For the second identity, put
$v(\theta)(z)=F_{\exp(i\theta)}(a(\theta)z)$ on the branch in
Lemma~\ref{lem:root}, and $\lambda(\theta)=r/a(\theta)$.
The factorial decay of $v(\theta)$ permits termwise differentiation
of $v(\theta)$ and $A(\exp(i\theta))v(\theta)$ in $\ell^2$;
the differentiated coefficients have only additional polynomial factors.
We differentiate $A$ only on these vectors. Operator-norm derivatives
of $E$ were established separately in \eqref{eq:tailglobal}.

Apply $\ell$ to the differentiated eigenrelation. The identities
$\ell(v)=1$ and $\ell A(q_*)=\lambda\ell$ give
$\ell A'v=\lambda'$, with $A'v$ denoting the derivative on the fixed
vector $v$. Since $Pv=c\ell^*$ and $C(0)v=\lambda^2v$, each partial
derivative of $v^*Ev$ is $-2c\re(\overline\lambda\lambda')$.
It vanishes by \eqref{eq:stationaryderiv}.

\subsection{A Taylor form on a complement of the kernel}
Let $E(t)$ be a twice continuously differentiable family, in operator norm, of bounded self-adjoint operators on a complex Hilbert space, for $t\in\R^p$ in a ball about zero. Let $v\ne0$ satisfy $E(0)v=0$ and $v^*E_i(0)v=0$ for $1\le i\le p$. Choose a closed complex complement $H$ of $\C v$, and let $Q_H$ project orthogonally onto $H$. Define
\begin{equation}\label{eq:taylorblocks}
\begin{aligned}
 L(t)&=Q_HE(t)|_H,\\
 G_i(t)&=\int_0^1 Q_HE_i(ut)v\,du,\\
 B_{ij}(t)&=\int_0^1(1-u)v^*E_{ij}(ut)v\,du.
\end{aligned}
\end{equation}
Let $\Bcal(t)$ be the real symmetric form on $H_{\R}\oplus\R^p$ with blocks $L(t),G(t),B(t)$ and real parts in the cross terms. In coordinates, a Hermitian $L=A+iB$ becomes $\left(\begin{smallmatrix}A&-B\\B&A\end{smallmatrix}\right)$, and a complex cross column $G_i$ becomes $(\re G_i,\im G_i)^T$.

\begin{lemma}[Contact lemma]\label{lem:contact}
If $\Bcal(t)\succeq\eta\id$ with $\eta\ge0$, then for $x=y+\alpha v$, $y\in H$,
\begin{equation}\label{eq:contactcoercivity}
 x^*E(t)x\ge\eta(\norm y^2+|\alpha|^2|t|^2).
\end{equation}
If $\eta>0$ and $t\ne0$, then $E(t)$ is coercive. If the bound holds at $t=0$ with $\eta>0$, then $\ker E(0)=\C v$.
\end{lemma}
\begin{proof}
Multiply $x$ by a unimodular scalar to make $\alpha$ real. Its component in the complex subspace $H$ remains in $H$. Taylor's integral formula gives $Q_HE(t)v=\sum_i t_iG_i(t)$ and $v^*E(t)v=\sum_{ij}t_it_j B_{ij}(t)$. Hence
\begin{equation}\label{eq:realification}
 x^*E(t)x=\inner{\Bcal(t)(y,\alpha t)}{(y,\alpha t)}_{\R}.
\end{equation}
This gives \eqref{eq:contactcoercivity}. For fixed $t\ne0$ and $\eta>0$, the lower bound controls $\|x\|^2$, since $\|x\|\le\|y\|+|\alpha|\,\|v\|$. At $t=0$ the bound with $\eta>0$ forces $y=0$ for every $x\in\ker E(0)$. Since $E(0)v=0$, the kernel is exactly $\C v$.
\end{proof}

\subsection{Positivity of the Taylor form at the center}
Take $p=2$ and $H=\{x:x_1=0\}$, a complex complement because $v_1=a_*\ne0$. At the center, $L(0)=Q_HE(0)|_H$, $G_i(0)=Q_HE_i(0)v$ and $B_{ij}(0)=\frac12v^*E_{ij}(0)v$. For $m=20$, the finite real form has dimension $2(m-1)+2=40$. The code uses $v_m$, the head Fourier coefficients and the interval
for $q_*$ to enclose each entry. It rounds the midpoints to denominator
$10^{24}$ and checks entry errors below $10^{-18}$. Exact elimination
gives a strict lower bound of $0.000061\id$ for the rounded matrix.

Extend this $40\times40$ form to the omitted coordinates by $\mathcal D$, which is above $0.009\id$ there. Section~\ref{sec:tail} bounds the omitted $L$ correction by $T_0$ and the two omitted cross columns together by $\sqrt2T_1$, using $\norm v<1$. In the scalar block, the difference between the full and head angular derivatives has zero head-head block. Its quadratic form on $v$ is therefore at most $2T_2\norm v\norm{v-v_m}$ in modulus. The code checks $\norm{v-v_m}<10^{-17}$ using \eqref{eq:vtail}, and bounds the four scalar entries' total error by $10^{-14}$. Thus the total error from the omitted coordinates is bounded by
\begin{equation}\label{eq:localerror}
 T_0+3T_1+10^{-14}<10^{-6}.
\end{equation}
The finite midpoint rounding error has operator norm at most $40\cdot10^{-18}<10^{-7}$. Consequently
\begin{equation}\label{eq:contactmargin}
 \Bcal(0)\succ 0.000059\id.
\end{equation}

\subsection{Variation over the contact square}
Set $\delta=0.0005$. For $|t_i|\le\delta$, the definitions \eqref{eq:taylorblocks} and the fundamental theorem of calculus give
\begin{equation}\label{eq:localvariation}
\begin{split}
 \norm{\Bcal(t)-\Bcal(0)}\le \delta\bigg[ &D_{10}+D_{01}
 +\frac{V_{20}+2V_{11}+V_{02}}2\\
 &+\frac{S_{30}+3S_{21}+3S_{12}+S_{03}}6\bigg].
\end{split}
\end{equation}
For the upper block, use first derivatives of $E$. For the two cross
columns, integrate second-derivative bounds with weight $u$, whose
integral is $1/2$. For the four scalar entries, use third derivatives
with weight $u(1-u)$, whose integral is $1/6$.
Summing these bounds with $D,V,S$ from \eqref{eq:derivative-norms} gives
\eqref{eq:localvariation}. The verifier bounds it by $9\cdot10^{-6}$.
Together with \eqref{eq:contactmargin}, this gives
$\Bcal(t)\succ 5\cdot10^{-5}\id$ throughout the square.
Lemma~\ref{lem:contact} proves $E(t)\succeq0$, with coercivity away
from the center. The reality of $P$ gives
$E(\overline q_1,\overline q_2)=\overline{E(q_1,q_2)}$ and the same
conclusion on the conjugate square.

\section{A finite cover away from equality}\label{sec:global}
We finish the certificate by proving \eqref{eq:schur} strictly on a
finite cover outside the contact regions. On each closed rational
rectangle, four vertex bounds and two second-derivative bounds suffice.
\subsection{Charts on the circle and interpolation}
The whole unit circle is covered by the two rational charts
\begin{equation}\label{eq:chart}
 q=\epsilon\frac{1-u^2+2iu}{1+u^2},\qquad\epsilon\in\{1,-1\},\quad -1\le u\le1.
\end{equation}
A rational $u$ gives a rational point on the circle. In either chart the angle is $2\arctan u$ plus a constant, so $|\theta'(u)|\le2$ and $|\theta''(u)|\le2$. The chain rule for the norm derivatives of $E$ in \eqref{eq:derivative-norms} gives
\begin{equation}\label{eq:chartbounds}
 \norm{\partial_{u_1}^2 E}\le4D_{20}+2D_{10}<\frac3{40},\qquad
 \norm{\partial_{u_2}^2 E}\le4D_{02}+2D_{01}<\frac{23}{1000}.
\end{equation}
Compression to the first $m$ coordinates preserves these bounds.

\begin{lemma}[Bilinear interpolation]\label{lem:bilinear}
Let $H(u,v)$ be a twice continuously differentiable Hermitian matrix-valued function on a rectangle of widths $l_1,l_2$. Suppose the separate second derivative norms are bounded by $D_1,D_2$. If all four vertices satisfy $H\succeq\gamma\id$, then throughout the rectangle
\begin{equation}\label{eq:interpolation}
 H\succeq\left(\gamma-\frac{D_1l_1^2+D_2l_2^2}{8}\right)\id.
\end{equation}
\end{lemma}
\begin{proof}
For a real scalar $g$ on $[a,b]$ with $|g''|\le D$, its linear interpolant $I g$ satisfies $|g(x)-Ig(x)|\le D(x-a)(b-x)/2\le D(b-a)^2/8$. This follows by comparing $g-Ig$ with $\pm D(x-a)(b-x)/2$ using convexity. Apply the estimate to each unit-vector quadratic form of $H$, one variable at a time. Each interpolation is a convex combination and preserves the other error bound. The bilinear interpolant is a convex combination of the vertex matrices, all bounded below by $\gamma\id$, giving \eqref{eq:interpolation}.
\end{proof}

\subsection{Certified vertex bounds}
The first $m$ columns of $C$ involve only the first $m+2$ coordinates. Thus $E_{\rm hh}$ uses only the $(m+2)\times(m+2)$ compression of $P$. Let $\widehat P,\widehat r$ be rational midpoint approximations to this compression and $r$. The code checks $|P_{ij}-\widehat P_{ij}|<10^{-19}$ per entry, $|r-\widehat r|<10^{-22}$, and the row-sum bound $\norm{P_{[m+2]}}<1$. Both $r$ and $\widehat r$ lie in $(0.7,R)$. By \eqref{eq:Abound}, $\norm{C},\norm{\widehat C}<3$. Since $C$ scales as $r^2$, $\norm{C-\widehat C}<10^{-20}$. Changing $P$ and then $C$ in \eqref{eq:intro-lyap} gives
\begin{equation}\label{eq:referenceerror}
 \norm{E_{\rm hh}-\widehat E_{\rm hh}}\le(1+3^2)(m+2)10^{-19}+6\cdot10^{-20}<10^{-16}.
\end{equation}
Thus \eqref{eq:referenceerror} controls the vertex evaluations, while
\eqref{eq:chartbounds} controls $E_{\rm hh}$ between vertices.

At a rational vertex, \eqref{eq:Ccolumns} gives a common integer denominator for $\widehat E_{\rm hh}$. Round it to a Hermitian matrix $H/2^{80}$ with Gaussian integer entries in $H$. The real and imaginary errors per entry are at most $2^{-80}$, giving operator error at most $2m\,2^{-80}$. For a proposed lower bound $\gamma$ of denominator $2^{60}$, exact fraction-free elimination tests $H-(\lceil2^{80}\gamma\rceil+2m)\id$. Positive leading pivots prove $\widehat E_{\rm hh}\succeq\gamma\id$. A floating-point eigensolver suggests the initial bound. The integer pivots described in Appendix~\ref{sec:repro} determine whether the bound is accepted.

The acceptance test combines the reference error $10^{-16}$ from
\eqref{eq:referenceerror}, the Schur cost $b^2/0.009$ from
\eqref{eq:schur}, and the interpolation error from
Lemma~\ref{lem:bilinear}. For side lengths $l_1,l_2$, it is
\begin{equation}\label{eq:accept}
 \min_{\rm vertices}\gamma > \underbrace{10^{-16}+b^2/0.009}_{\mathrm{loss}}+
 \frac{(3/40)l_1^2+(23/1000)l_2^2}{8}.
\end{equation}
The fixed loss is less than $5\times10^{-13}$. Passing the acceptance test
gives a coercive Schur complement. Then \eqref{eq:tailpositive} and
completion of the square give coercivity of $E$.

\subsection{Coverage of the parameter domain}\label{sec:coverage}
For each pair of chart signs, simultaneous conjugation reduces the
domain to $[0,1]\times[-1,1]$. The verifier starts with this closed
rectangle and accepts a cell only if it lies wholly in a contact region
or passes \eqref{eq:accept}. Otherwise it bisects the direction with
larger $D_i l_i^2$. The test fails if the depth limit is reached.
The closed children cover their parent, so successful termination
certifies the whole domain, including its boundary.

The contact test applies only when both chart signs are negative and the whole rectangle lies in $[u_c-0.00024,u_c+0.00024]^2$, where $u_c=1/t_0$ from \eqref{eq:center}. This is the conjugate contact, since $-q(1/t_*)=\overline{q(t_*)}$. As $t_0,t_*>1$, Lemma~\ref{lem:root} gives $|1/t_*-1/t_0|\le\rho$. Every point of such a contact rectangle is therefore within angular distance $2(0.00024+\rho)<0.0005$ in each coordinate of the contact, so Section~\ref{sec:contact} applies throughout that rectangle. These cells are accepted by the contact lemma. All other cells, including pairs with one coordinate near each contact, remain in the strict rectangle test.

\begin{table}[htbp]
 \centering
 \caption{Subdivision counts for the four charts. Depth is the largest depth of an accepted interpolation cell. Margins are rounded approximations of the rational lower bounds for the surplus in \eqref{eq:accept}. Vertex counts are cumulative.}\label{tab:global}
 \small
 \begin{tabular}{@{}lrrrrr@{}}\toprule
 Chart & Interpolation cells & Contact cells & Depth & Min. margin & Vertices\\\midrule
 $(+,+)$ &61&0&7&$1.89\,10^{-6}$&82\\
 $(+,-)$ &69&0&7&$4.16\,10^{-5}$&173\\
 $(-,+)$ &859&0&13&$3.33\,10^{-8}$&1132\\
 $(-,-)$ &2670&31&32&$1.26\,10^{-13}$&4118\\\midrule
 Total&3659&31& & &4118\\\bottomrule
 \end{tabular}
\end{table}
The counts in Table~\ref{tab:global} are from Listing~1 in \cite{Trung}.

\begin{proof}[Proof of Theorem~\ref{thm:certificate}]
Lemmas~\ref{lem:root} and~\ref{lem:lifting} give the simple zero and
the coercive $P$. Section~\ref{sec:contact} proves nonnegativity on
the contact regions, with the stated kernels at the centers and
coercivity elsewhere. All remaining cells satisfy \eqref{eq:accept},
so the Schur complement and \eqref{eq:tailpositive} give coercivity
there as well. This proves Theorem~\ref{thm:certificate}.
\end{proof}

\subsection{Identification of all minimizing pairs}
An interval computation identified the two minimizing phases of
\(W_0\) in \cite[Theorem~9]{Evidence2026}. We obtain them independently
as equality cases of the unrestricted certificate in
Theorem~\ref{thm:certificate}.
\begin{corollary}[Restricted minimizers]\label{cor:minimizers}
The pairs $(q,a)$ with $q\in\T$, $F_q(a)=0$ and $|a|=W_0$ are exactly $(q_*,a_*)$ and $(\overline q_*,\overline a_*)$.
\end{corollary}
\begin{proof}
For such a pair, $f(z)=F_q(az)$ lies in $\Hh$ and $A(q)f=(r/a)f$ with $|r/a|=1$. Thus $f^*E(q,q)f=0$. Theorem~\ref{thm:certificate} gives $q=q_*$ or $q=\overline q_*$. In the first case, $f\in\C v$. Since both functions equal one at zero, $f=v$, and their first derivatives at zero give $a=a_*$. The conjugate case follows in the same way.
\end{proof}

\begin{corollary}\label{cor:boundary-stability}
Suppose \(f\ne0\) is entire and \(f^{(n)}(z_n)=0\) with \(|z_n|=1\)
for every \(n\). Write \(p_j=z_{2j}/z_{2j+1}\), \(r_j=z_{2j+1}/z_{2j+2}\)
and \(Q_+=q_*,\ Q_-=\overline q_*\). There is a constant \(c>0\),
independent of the zeros, such that
\[
 \log\frac{\tau(f)}{W}\ \ge\
 c\limsup_{N\to\infty}\frac1N\sum_{j=0}^{N-1}
        \min_{\sigma\in\{+,-\}}\bigl(|p_j-Q_\sigma|^2+|r_j-Q_\sigma|^2\bigr).
\]
\end{corollary}
\begin{proof}
The case \(\tau(f)=\infty\) is immediate. Near each equality point,
\eqref{eq:contactcoercivity} bounds
\(P-C^*PC\) below by a constant times the squared distance to that
point times \(P\). Indeed, in the decomposition \(x=y+\alpha v\)
we have \(\|x\|^2\le2(\|y\|^2+|\alpha|^2\|v\|^2)\), and chord length
is at most angular distance. Off these neighborhoods the defect has
a positive lower bound by compactness and norm continuity.
Consequently \(\|A(p)A(r)\|_P^2\le1-\gamma D\), where
\(D=\min_\sigma(|p-Q_\sigma|^2+|r-Q_\sigma|^2)\) and \(\gamma>0\) is fixed.
For \(g_j(z)=f^{(2j)}(z_{2j}z)\), integration at the two zeros gives
\(g_j=z_{2j}z_{2j+1}W^{-2}A(p_j)A(r_j)g_{j+1}\).
For every \(t>\tau(f)\) the Cauchy bounds used in
Proposition~\ref{prop:criterion} give \(\|g_N\|_P\le C_t t^{2N}\).
Multiplying the pair bounds and using
\(1-\gamma D\le \exp(-\gamma D)\) gives the result after taking
logarithms, letting \(N\to\infty\), and then letting
\(t\downarrow\tau(f)\), with \(c=\gamma/4\).
\end{proof}

\begin{remark}
Eremenko states the conjectural equality for the Whittaker constant using the minimum over $|q|\le1$ \cite[Conjecture~7]{Eremenko2026}. His displayed exponent $n(n-1)$ corresponds to $F_{q^2}$ in the normalization \eqref{eq:F}. The map $q\mapsto q^2$ is surjective on both the closed unit disk and $\T$, so the two normalizations give the same infimum on either domain. For $F_q$, allowing $|q|\le1$ gives the same minimum as \eqref{eq:F}. Compactness gives a minimizing zero $(q_0,a)$ on the closed disk. If $|q_0|<1$, the holomorphic function $q\mapsto F_q(a)$ has an isolated zero there: it cannot vanish identically, since its continuous extension to $q=1$ equals $\e^a$. Choose a small circle about $q_0$ inside $\D$ on which it is nonzero. For $a'$ close enough to $a$, Rouch\'e's theorem gives a zero of $q\mapsto F_q(a')$ inside this circle. Choosing $|a'|<|a|$ contradicts minimality, proving the equivalence.
\end{remark}

\section{Zeros in rotating tangent disks}\label{sec:tangent}

For \(0\le h\le1\), let \(K_h=\{u:|u-(1-h)|\le h\}\).
The condition \(Q^nz_n\in K_h\) prescribes a rotation orbit at \(h=0\)
and allows arbitrary zeros in the unit disk at \(h=1\).
On the smaller disks below, the zeros may move independently without
changing the least exponential type.

\begin{theorem}\label{tan:threshold}
Let \(|Q|=1\), and suppose that \(F_Q(a)=0\) with \(|a|\le3/4\).
For \(0\le h\le1/100\), the least exponential type of a nonzero entire
function \(f\) satisfying
\[
  f^{(n)}(z_n)=0,\qquad Q^n z_n\in K_h\qquad(n\ge0)
\]
is \(|a|\). The function \(f(z)=F_Q(az)\) attains this value.
\end{theorem}

\begin{proof}
Write \(B(z)=F_Q(az)=\sum b_kz^k\), where \(b_k=Q^{\binom k2}a^k/k!\).
The rotation example in Section~\ref{sec:intro} attains \(|a|\).

Suppose that \(\tau(f)<|a|\). Set \(u_j=Q^jz_j\) and
\(x_j=f^{(j)}(0)/(a^jQ^{\binom j2})\). By Cauchy's estimate and
Stirling's formula, \(|x_j|\le C\gamma^j\) for some \(\gamma<1\).
Taylor expansion at the origin gives
\[
                 \sum_{k\ge0}b_k u_j^k x_{j+k}=0\qquad(j\ge0).
\]
We seek a change of sequence that, at \(u_j=1\), expresses the first
term as a weighted average of the subsequent terms. For the perturbed rows, the weighted norm bound
\eqref{tan:row} will suffice.

Put \(\beta=16/25\), \(r=\beta^{-1/2}=5/4\), and
\[
 H(z)=\frac{B(z)}{1-z},\qquad
 K(z)=\frac{1}{(1-\beta z)H(z)},\qquad T_u(z)=B(uz)K(z).
\]
For \(g(z)=\sum g_nz^n\) write \(\|g\|_r=\sum_{n\ge0}|g_n|r^n\).
For \(k\ge1\), put \(\lambda_k=(1-\beta)\beta^{k-1}\), and define
\[
      |g|_\lambda^2=\sum_{k\ge1}\frac{|g_k|^2}{\lambda_k}.
\]
Then \(|g|_\lambda\le(4/3)\|g\|_r\). All \(T_u\) have constant term
one. At \(u=1\), \(T_1(z)=(1-z)/(1-\beta z)\), so its coefficient
of \(z^k\) is \(-\lambda_k\) for \(k\ge1\). We show that
\begin{equation}\label{tan:row}
                       |T_u|_\lambda^2\le1\qquad(u\in K_{1/100}).
\end{equation}

We first deduce the theorem from \eqref{tan:row}.
The bounds proved below give finite \(r\)-norms for both \(K\) and
\(K^{-1}\). Let \(S\) be the forward shift, \((Sx)_j=x_{j+1}\), and put
\(y=K^{-1}(S)x\). The series in \(S\) converge absolutely on bounded
sequences, \(x=K(S)y\), and \(y\) also decays geometrically.
The Taylor equations become
\(\sum_{k\ge0}([z^k]T_{u_j})y_{j+k}=0\). Define
\(V_j=(1-\beta)\sum_{k\ge0}\beta^k|y_{j+k}|^2\).
By Cauchy--Schwarz and \eqref{tan:row},
\[
 |y_j|^2\le\sum_{k\ge1}\lambda_k|y_{j+k}|^2=V_{j+1}.
\]
Hence \(V_j=(1-\beta)|y_j|^2+\beta V_{j+1}\le V_{j+1}\).
Also \(V_j\to0\), so all \(V_j\) vanish. It follows that \(y=0\),
then \(x=0\), and hence \(f=0\).

It remains to prove the Wiener bounds and \eqref{tan:row}.
Since \(B(1)=0\), we have \(H(0)=1\)
and \([z^n]H=-\sum_{k>n}b_k\) for \(n\ge1\). With \(c=3/4\), let
\[
 L(t)=\sum_{n\ge1} t^n\sum_{k>n}\frac{c^k}{k!}
     =\frac{\exp(ct)-1-t(\exp(c)-1)}{t-1}.
\]
At \(t=r\) this gives
\[
 \begin{split}
 \|H-1\|_r&\le L(r)=4\exp(15/16)-5\exp(3/4)+1<2/3,\\
 \|H'\|_r&\le L'(r)=16\exp(3/4)-13\exp(15/16)<7/10.
 \end{split}
\]
For the last inequalities one may use
\(2.116<\exp(3/4)<2.118\) and \(2.553<\exp(15/16)<2.554\).
For \(0<t\le1\) the sum through degree six in the exponential series
has remainder at most \((8/7)t^7/7!\).
The geometric series for \(H^{-1}\) now gives
\(\|H^{-1}\|_r<3\), hence \(\|K\|_r<15\).

The derivative of \(T_u\) at \(u=1\) is
\[
 K(z)zB'(z)=-\frac{z}{1-\beta z}
       +\frac{z(1-z)}{1-\beta z}\frac{H'(z)}{H(z)}.
\]
The first term has \(\lambda\)-seminorm \(1/(1-\beta)=25/9\).
The first factor in the second term has \(r\)-norm
\(r+(1-\beta)r^2/(1-\beta r)=65/16\). Consequently
\[
 |K(z)zB'(z)|_\lambda
   <25/9+(4/3)(65/16)(7/10)\,3<15 .
\]
For \(|u|\le1\) we also have
\(\left|\partial_u^2T_u\right|_\lambda
 \le(4/3)\,15(cr)^2\exp(cr)<50\).
If \(u\in K_{1/100}\), then \(|1-u|\le1/50\). Taylor's formula along
the segment from \(1\) to \(u\) gives
\[
                  |T_u-T_1|_\lambda\le(31/2)|1-u|.
\]

Since \(\sum_{k\ge1}\lambda_k=1\), expansion of the square yields
\[
 |T_u|_\lambda^2
     =1-2\operatorname{Re}\bigl(K(1)B(u)\bigr)+|T_u-T_1|_\lambda^2.
\]
Here \(K(1)B'(1)=-1/(1-\beta)\) and
\(|K(1)B''(u)|\le15c^2\exp(c)<18\) on the unit disk. Thus
\[
 |T_u|_\lambda^2\le
 1-\frac{50}{9}\operatorname{Re}(1-u)
    +\bigl((31/2)^2+18\bigr)|1-u|^2 .
\]
The disk condition gives \(|1-u|^2\le\operatorname{Re}(1-u)/50\).
This proves \eqref{tan:row}, since
\(50/9-\bigl((31/2)^2+18\bigr)/50=703/1800>0\).

\end{proof}

\section{Finite cycles and phase dispersion}\label{sec:cycles}

Write \(m=W_0\). At a minimizing phase, each minimizing cycle carries
nonnegative contact weights whose sum is one. The criterion below says
that \(W=m\) exactly when, along a sequence of even periods tending to
infinity, the weighted average of the normalized nodes has modulus
tending to one. Thus the phases concentrate with respect to the
contact weights. The proof of the criterion is independent of Theorem~\ref{thm:main}.

For $Q\in\T$, $p\ge2$ and $v=(v_0,\ldots,v_{p-1})\in\overline\D^p$,
define
\begin{equation}\label{cy:matrix}
 M_{p,Q}(z,v)_{ij}
 =\sum_{\substack{k\ge0\\i+k\equiv j\;(\mathrm{mod}\ p)}}
       Q^{\binom k2}\frac{(zv_i)^k}{k!},
 \qquad \Delta_{p,Q}(z,v)=\det M_{p,Q}(z,v).
\end{equation}
Indices run from $0$ to $p-1$. 
Define
\[
 \rho_p(Q)=\inf\{|a|:\Delta_{p,Q}(a,v)=0,\
                              v\in\overline\D^p\}.
\]

For the criterion, fix a minimizing phase $Q$ and a zero $a$ with $|a|=m$.
Put $\rho_p=\rho_p(Q)$ and
\[
 \mathcal S_p=\{(z,v):|z|=\rho_p,\ v\in\overline\D^p,\
                                      \Delta_{p,Q}(z,v)=0\}.
\]
The minima are attained, and Lemma~\ref{cy:simple} below shows
that their zeros are simple for \(p\ge4\).
For \(p\ge4\), define at a contact
\begin{equation}\label{cy:weights}
 \kappa_i=\frac{v_i\,\partial_{v_i}\Delta_{p,Q}(z,v)}
                        {z\,\partial_z\Delta_{p,Q}(z,v)}.
\end{equation}
The weights satisfy
\begin{equation}\label{cy:kkt}
 \kappa_i\ge0,\qquad |v_i|<1\Longrightarrow\kappa_i=0,\qquad
                         \sum_i\kappa_i=1.
\end{equation}
These properties, proved below, make the weights a probability
distribution supported on boundary nodes.
Define the contact dispersion by
\begin{equation}\label{cy:dispersion-definition}
 \delta_p(Q)=1-\max_{(z,v)\in\mathcal S_p}
                             \left|\sum_i\kappa_i v_i\right|.
\end{equation}

\begin{theorem}[Dispersion criterion]\label{cy:dispersion}
Fix any phase $Q$ attaining $m=W_0$. For every $p\ge4$,
\begin{equation}\label{cy:linear-gap}
             0\le\log\frac m{\rho_p(Q)}\le99\,\delta_p(Q).
\end{equation}
In particular
\begin{equation}\label{cy:criterion}
 W=m
 \quad\Longleftrightarrow\quad
 \liminf_{\substack{p\to\infty\\2\mid p}}\delta_p(Q)=0.
\end{equation}
\end{theorem}

\subsection{Cycle determinants}

The determinant estimates in this and the next subsection hold for
every \(Q\in\T\). We shall also use the elementary bound
\begin{equation}\label{cy:elementary-bound}
 \log 2\le W\le m<\frac34.
\end{equation}
Only the last inequality needs an additional observation. Put
$Q_0=(-3+4i)/5$, $z_0=-(732+119i)/1000$, and
$P_4(z)=\sum_{k=0}^4Q_0^{\binom k2}z^k/k!$.
Direct rational calculation gives
\[
 |P_4(z_0)|<\frac1{700},\qquad
 |P_4(Q_0z_0)|>\frac74,\qquad |z_0|<\frac{149}{200}.
\]
For $|z|\le3/4$, the omitted tail is at most
$(3/4)^5/[5!(1-1/8)]<1/400$. Thus
$|F_{Q_0}(z_0)|<1/250$ and
$|F_{Q_0}'(z_0)|>3/2$, using $F_{Q_0}'(z)=F_{Q_0}(Q_0z)$.
On $|z-z_0|=1/200$, the linear term has modulus greater than
$3/400$, whereas its error is less than $1/250+3/80000$ because
$|F_{Q_0}''(z)|\le\e^{|z|}<3$ there.
Rouch\'e's theorem gives a zero in this circle, which lies in
$|z|<3/4$.

Every term in the determinant has
total degree divisible by $p$. Hence
\begin{equation}\label{cy:first-coefficient}
 \Delta_{p,Q}(z,v)=G_{p,Q,v}(z^p)
       =1+C_p(Q,v)z^p+O(z^{2p}).
\end{equation}
If $\Delta_{p,Q}(a,v)=0$, choose a nonzero null vector $y$ and extend
it by $y_{n+p}=y_n$. The function
\begin{equation}\label{cy:entire-cycle}
 f(z)=\sum_{n\ge0}y_nQ^{\binom n2}\frac{(az)^n}{n!}
\end{equation}
is nonzero, has type at most $|a|$, and satisfies
$f^{(n)}(Q^{-n}v_{n\bmod p})=0$ for every $n\ge0$.
These assertions follow by differentiating the series and using the
corresponding row of \eqref{cy:matrix}. In particular every such root
has modulus at least $W$.

For a nonempty subset $I$ of $\{0,\ldots,p-1\}$, let $d_i$ be the
positive cyclic distance from $i\in I$ to the next point of $I$.
A singleton has distance $p$.

\begin{lemma}\label{cy:coefficient}
The coefficient $C_p$ is homogeneous of degree $p$, invariant under
cyclic permutation of the nodes, and satisfies
\begin{equation}\label{cy:cyclic-formula}
 C_p(Q,v)=
 \sum_{\varnothing\ne I\subset\{0,\ldots,p-1\}}
 (-1)^{|I|-1}\prod_{i\in I}
       \frac{Q^{\binom{d_i}{2}}v_i^{d_i}}{d_i!}.
\end{equation}
Moreover, if
$A_p(Q)=\max_{v\in\overline\D^p}|C_p(Q,v)|$, then
\begin{equation}\label{cy:coefficient-lower}
 A_p(Q)>\frac25W^{1-p}.
\end{equation}
\end{lemma}

\begin{proof}
In a determinant term of degree $p$, the positive increments make
exactly one circuit. Its support is $I$, its increments are the $d_i$,
and its permutation sign is $(-1)^{|I|-1}$.
This proves \eqref{cy:cyclic-formula} and its stated symmetries.

Let
\[
 G_0(z)=1,\qquad
 G_n(z;x_0,\ldots,x_{n-1})
 =\int_{x_0}^{z}G_{n-1}(t;x_1,\ldots,x_{n-1})\,dt,
\]
and put $g_n(x)=G_n(0;x)$ and
$H_n=\max_{x\in\overline\D^n}|g_n(x)|$.
The polynomials $G_n$ have the Gontcharoff normalization
$G_n^{(n)}=1$ and $G_n^{(k)}(x_k)=0$ for $0\le k<n$.
In this normalization, Buckholtz's inequalities as recorded by
Shaw \cite[p.~239, (1.2)]{Shaw1971}, give
\begin{equation}\label{cy:buckholtz}
 \frac25W^{-n}<H_n\le W^{-n}\qquad(n\ge1).
\end{equation}
The maximum over the closed polydisk equals the maximum over its
distinguished boundary.

In \eqref{cy:cyclic-formula}, set $v_i=Q^ix_i$ for $i<p-1$ and
$v_{p-1}=u$. Then
\begin{equation}\label{cy:closing-coefficient}
 [u]\,C_p(Q,Q^0x_0,\ldots,Q^{p-2}x_{p-2},u)
       =Q^{\binom{p-1}{2}}g_{p-1}(x_0,\ldots,x_{p-2}).
\end{equation}
Indeed, a term linear in $u$ has final increment $1$.
The remaining increments form a composition of $p-1$, with the
signs of the iterated integral. Their powers of $Q$ telescope by
$\binom d2+id=\binom{i+d}{2}-\binom i2$.
Choose $x$ attaining $H_{p-1}$ and extract the coefficient on
$|u|=1$ by Cauchy's formula. Thus $A_p(Q)\ge H_{p-1}$, and
\eqref{cy:buckholtz} proves \eqref{cy:coefficient-lower}.
\end{proof}

\subsection{Approximation with a prescribed phase}

\begin{proposition}\label{cy:closure}
For every $Q\in\T$ and $p\ge2$,
\begin{equation}\label{cy:fixed-phase-bound}
 W\le\rho_p(Q)\le
 W\left(\frac{5\e p}{2(p-1)}\right)^{1/(p-1)}.
\end{equation}
Consequently $\rho_p(Q)\to W$ and $A_p(Q)^{1/p}\to W^{-1}$,
uniformly in $Q$.
\end{proposition}

\begin{proof}
Write $G=G_{p,Q,v}$. In the determinant expansion, a tuple of
increments determines at most one permutation. Therefore
\[
 |\Delta_{p,Q}(z,v)|\le\e^{p|z|},\qquad
 |G(w)|\le\exp(p|w|^{1/p}).
\]
Jensen's formula, used at radii $t$ and $\e^pt$, gives
$N_G(t)\le\e t^{1/p}$ for the zero-counting function.
Since $G(0)=1$ and its order is at most $1/p<1$, its genus-zero
Hadamard product gives $C_p=-\sum_\alpha\alpha^{-1}$.
If $r$ is the nearest-zero modulus in the variable $z$, then
\begin{equation}\label{cy:coefficient-root}
 |C_p(Q,v)|
 \le\int_{r^p}^{\infty}\frac{N_G(t)}{t^2}\,dt
 \le\frac{\e p}{p-1}r^{1-p}.
\end{equation}
If $G$ has no zero, it is constant and $C_p=0$.
Every finite $r$ is at least $W$ by \eqref{cy:entire-cycle}.
Thus $A_p(Q)\le\e pW^{1-p}/(p-1)$, which, together with
\eqref{cy:coefficient-lower}, proves the claimed coefficient limit.

Choose $v$ attaining $A_p(Q)>0$. Its determinant has a zero, and
\eqref{cy:coefficient-root} and \eqref{cy:coefficient-lower} give
the upper bound in \eqref{cy:fixed-phase-bound}.
The lower bound again follows from \eqref{cy:entire-cycle}.
\end{proof}

\begin{lemma}\label{cy:simple}
If $p\ge4$, the function $G_{p,Q,v}$ has at most one zero, counted
with multiplicity, whose modulus is at most $(4/5)^p$.
\end{lemma}

\begin{proof}
On $|z|=2$, the Euclidean norm of each row of $M_{p,Q}(z,v)$ is at most
\[
 L_p=\left(\frac1p\sum_{j=0}^{p-1}
                       \e^{4\cos(2\pi j/p)}\right)^{1/2}.
\]
This follows by removing phases in each congruence class and applying
finite Parseval to $\e^{2z}$.
If $\e^{2(z+z^{-1})}=\sum_{n\in\mathbb Z}a_{|n|}z^n$, then
\[
 a_n=\sum_{k\ge0}\frac{2^{2k+n}}{k!(k+n)!},\qquad
 a_{n+1}\le\frac2{n+1}a_n.
 \]
Hence $L_p^2=a_0+2\sum_{j\ge1}a_{jp}
\le a_0+2\sum_{j\ge1}a_{4j}=\cosh^2 2$.
Hadamard's inequality and Jensen's formula now give
\[
 \sum_\alpha\log^+\frac2{|\alpha|^{1/p}}\le\log\cosh2,
\]
where the zeros of $G_{p,Q,v}$ are counted with multiplicity.
Two zeros of the stated size would make the left side at least
$2\log(5/2)>\log4>\log\cosh2$, a contradiction.
\end{proof}

\subsection{The contact weights}

Return to the minimizing phase \(Q\) fixed above.
We first justify the contact definitions. The set \(\mathcal S_p\)
is nonempty and compact.
Indeed, the minimizing sequence stays in a compact annulus because
$W\le\rho_p\le m$: for $v_i=1$, the row sums at $z=a$ are $F_Q(a)=0$.
By Lemma~\ref{cy:simple}, $\partial_z\Delta_{p,Q}\ne0$ on
$\mathcal S_p$ whenever $p\ge4$.
For the local zero branch $z=z(v)$, \eqref{cy:weights} reads
$\kappa_i=-v_i z_{v_i}/z$.
Angular stationarity makes $\kappa_i$ real, and an interior
coordinate has $z_{v_i}=0$. Minimality along inward radii gives
$\kappa_i\ge0$. The sum follows by differentiating
$\Delta_{p,Q}(z,tv)=\Delta_{p,Q}(tz,v)$.

This proves \eqref{cy:kkt}.

Using the disks $K_h$ of Section~\ref{sec:tangent}, set
\begin{equation}\label{cy:tangent-minimum}
 \mu_p(h;Q)=\min\{|z|:\Delta_{p,Q}(z,v)=0,\ v_i\in K_h
                                      \text{ for every }i\}.
\end{equation}
Thus $\mu_p(1;Q)=\rho_p$ and $W\le\mu_p(h;Q)\le m$.
\begin{proposition}\label{cy:variation}
For every $p\ge4$, one has $0\le \delta_p(Q)\le1$ and
\begin{equation}\label{cy:first-variation}
 \log\mu_p(1-\delta;Q)
      =\log\rho_p+\delta_p(Q)\delta+o(\delta)
                 \qquad(\delta\downarrow0).
\end{equation}
\end{proposition}

\begin{proof}
Following a contact by $v_i(\delta)=\delta+(1-\delta)v_i$ gives
the derivative
$B(z,v)=\sum_i\kappa_i(1-\re v_i)$ of its logarithmic zero modulus.
To show that the derivative of the minimum is
$\min_{\mathcal S_p}B$, follow a contact with least $B$ for the upper
bound. For the lower bound, pull a minimizing configuration
back to $\overline\D^p$ by $v_i=\delta+(1-\delta)u_i$ and take a
convergent subsequence. Its limit belongs to $\mathcal S_p$.
The simple-zero branch there has a uniform first-order expansion.
Its value at $\delta=0$ is at least $\log\rho_p$, and its derivative
converges to the value of $B$ at the limiting contact.
Compactness supplies a finite collection of these branches.
This proves the minimum formula without requiring a unique
configuration or quadratic growth at the minimum.

A common rotation of the nodes sends $z$ to the opposite rotation
and leaves the weights unchanged. Since $\sum_i\kappa_i=1$,
minimizing $B$ over this rotation gives
$1-|\sum_i\kappa_i v_i|$.
This proves \eqref{cy:first-variation} and
\eqref{cy:dispersion-definition}. The bounds follow from
\eqref{cy:kkt}.
\end{proof}

\subsection{Concavity and the dispersion criterion}

\begin{proposition}\label{cy:concavity}
For every $p\ge4$, the function
$L_p(s)=\log\mu_p((1+s)^{-1};Q)$ is nondecreasing and concave on
$[0,\infty)$, and $L_p'(0+)=\delta_p(Q)$.
\end{proposition}

\begin{proof}
The monotonicity follows from the nested disks.
For $\re\zeta\ge0$, let
\[
 \phi_\zeta(v)=1-\frac{1-v}{1+\zeta(1-v)/2}.
\]
The Cayley coordinate $(1+v)/(1-v)$ turns this map into translation
by $\zeta$. Consequently
$\phi_\zeta(\overline\D)=K_{1/(1+\re\zeta)}$, including the point $1$
by continuity.

Write $\Delta_{p,Q}(z,v)^{-1}=\sum_{n\ge0}c_n(v)z^n$ at the origin.
Each $c_n$ is a polynomial in the nodes.
Given $0\le s_0<s_1$, choose
$0<r_j<\mu_p((1+s_j)^{-1};Q)$.
Compactness and Cauchy's estimate give
$|c_n(v)|\le M_jr_j^{-n}$ on $K_{1/(1+s_j)}^p$.
For fixed $u\in\overline\D^p$, apply the three-lines theorem to
$c_n(\phi_\zeta(u_0),\ldots,\phi_\zeta(u_{p-1}))$.
This function is bounded on the strip, and its bounds on the two
vertical lines are the stated Cauchy bounds.
At $s_\theta=(1-\theta)s_0+\theta s_1$ one obtains
\[
 |c_n(\phi_{s_\theta}(u))|
 \le M_0^{1-\theta}M_1^\theta
                       (r_0^{1-\theta}r_1^\theta)^{-n}.
\]
The inverse series therefore converges inside
$|z|<r_0^{1-\theta}r_1^\theta$ for every configuration in the
intermediate domain. Its product with the determinant is $1$.
Thus $\exp L_p(s_\theta)\ge r_0^{1-\theta}r_1^\theta$.
Letting the $r_j$ increase proves concavity.
Finally $1-(1+s)^{-1}=s+O(s^2)$, so
Proposition~\ref{cy:variation} identifies the derivative.
\end{proof}

\begin{proof}[Proof of Theorem~\ref{cy:dispersion}]
Theorem~\ref{tan:threshold} and \eqref{cy:entire-cycle} give
$\mu_p(1/100;Q)=m$.
Hence $L_p(99)=\log m$, whereas $L_p(0)=\log\rho_p(Q)$.
The right derivative of a concave function dominates every chord
slope from its left endpoint. Proposition~\ref{cy:concavity} gives
\eqref{cy:linear-gap}.
Proposition~\ref{cy:closure} then yields
\[
        W\ge m\exp\left(-99
             \liminf_{\substack{p\to\infty\\2\mid p}}\delta_p(Q)\right).
\]
If the liminf is zero, this and $W\le m$ prove equality.
Conversely, if $W=m$, then $W\le\rho_p(Q)\le m$ and
$W\le\mu_p(h;Q)\le m$. All these minima equal $m$, so every
$\delta_p(Q)$ vanishes.
\end{proof}

A purely analytic proof of Waldvogel's conjecture would thus follow
from a direct proof that some sequence of minimizing cycles of even
periods tending to infinity satisfies $|\sum_i\kappa_i v_i|\to1$.

\subsection{Restricting only the even nodes}\label{sec:even}

We next restrict only the even nodes and leave the odd nodes free.
For \(Q\in\T\), use the disks \(K_h\) of Section~\ref{sec:tangent}
and let $H_Q(h)$ be the infimum of $\tau(f)$ over nonzero entire functions
with $f^{(n)}(\xi_n)=0$ for every $n\ge0$ and
\[
 Q^{2j}\xi_{2j}\in K_h,\qquad |\xi_{2j+1}|\le1\quad(j\ge0).
\]

\begin{proposition}\label{prop:even-disks}
For every $|Q|=1$ and $0<h\le1$,
\begin{equation}\label{eq:even-comparison}
                  W\le H_Q(h)\le\frac{W}{\sqrt h}.
\end{equation}
In particular, $H_Q(1)=W$ and
\begin{equation}\label{eq:even-endpoint}
 0\le\limsup_{\varepsilon\downarrow0}
       \frac{H_Q(1-\varepsilon)-W}{\varepsilon}\le\frac W2.
\end{equation}
\end{proposition}

\begin{proof}
For $h=1$ the defining class gives $H_Q(1)=W$.
Assume $0<h<1$ and fix an even integer $p\ge2$.
Write $D_p(r,s)$ for the maximum of
$|C_p(Q,v)|$ when the even coordinates have modulus at most $r$
and the odd coordinates have modulus at most $s$. Cyclic symmetry
from Lemma~\ref{cy:coefficient} gives $D_p(r,s)=D_p(s,r)$.
For $v\in\overline{\mathbb D}^{\,p}$, apply the maximum principle
on $h\le|z|\le1$ to the Laurent polynomial
\[
 z\longmapsto C_p\bigl(Q,(zv_i)_{i\ {\rm even}},
                              (hv_i/z)_{i\ {\rm odd}}\bigr),
\]
where the two displayed groups occupy their original coordinates.
The modulus on either boundary circle is at most $D_p(h,1)$.
At $z=\sqrt h$, homogeneity therefore gives
\begin{equation}\label{eq:even-centered-coefficients}
                     D_p(h,1)\ge h^{p/2}A_p(Q).
\end{equation}

Let $B_{p,h}(Q)$ be the maximum of $|C_p(Q,v)|$ for even
coordinates in $K_h$ and odd coordinates in
$\overline{\mathbb D}$. For any $v\in\overline{\mathbb D}^{\,p}$,
the coefficient of $\zeta^p$ in
\[
 C_p\bigl(Q,(1-h+h\zeta v_i)_{i\ {\rm even}},
                         (\zeta v_i)_{i\ {\rm odd}}\bigr)
\]
is $C_p(Q,(hv_i)_{i\ {\rm even}},(v_i)_{i\ {\rm odd}})$.
Cauchy's coefficient estimate, followed by
\eqref{eq:even-centered-coefficients} and
Lemma~\ref{cy:coefficient}, yields
\begin{equation}\label{eq:even-translated-coefficients}
 B_{p,h}(Q)\ge D_p(h,1)
       \ge h^{p/2}A_p(Q)>
                     \frac25 h^{p/2}W^{1-p}.
\end{equation}

Choose nodes attaining $B_{p,h}(Q)$. Their nonzero coefficient
ensures a root by the argument in the proof of
Proposition~\ref{cy:closure}. If $\rho$ is the smallest root
modulus, the coefficient estimate there gives
\[
 B_{p,h}(Q)\le\frac{ep}{p-1}\rho^{1-p}.
\]
Its cycle function is admissible for $H_Q(h)$ because $p$ is even.
Combining the last two bounds,
\[
 H_Q(h)\le\rho\le
 \frac{W}{\sqrt h}
 \left(\frac{5ep}{2(p-1)\sqrt h}\right)^{1/(p-1)}.
\]
Let $p\to\infty$ through even integers. The lower bound in
\eqref{eq:even-comparison} follows from the definition of $W$.
Expansion of \((1-\varepsilon)^{-1/2}\) proves \eqref{eq:even-endpoint}.
\end{proof}

\section{Two integer sequences for the Whittaker constant}\label{sec:integer}

Let \(P_n\) and \(R_n\) be the integer polynomials given by
\begin{align}
 P_0(X)&=1,\qquad
 P_n(X)=\sum_{k=1}^n(-1)^{k-1}\binom nk X^{\binom k2}P_{n-k}(X),
       \label{eq:integer-poly}\\
 R_1(X)&=1,\qquad
 R_n(X)=1-\sum_{k=1}^{n-1}\binom{n-1}{k-1}X^{k(n-k)}R_k(X).
       \label{eq:reliability-recurrence}
\end{align}
The first recurrence holds for \(n\ge1\), the second for \(n\ge2\).
Let \(S_n\) and \(M_n\) be the sums of squares of the coefficients
of \(P_n\) and \(R_n\), respectively. Both are positive, since
\(P_n(0)=n!\) and \(R_n(0)=1\).

\begin{corollary}\label{cor:integer}
The approximations \(w_n=(n+1)\sqrt{S_n/S_{n+1}}\) and
\(g_n=n\sqrt{M_n/M_{n+1}}\) satisfy
\begin{equation}\label{eq:integer-rate}
 w_n=W\left(1+\frac1{4n}+O(n^{-2})\right),\qquad
 g_n=W\left(1+\frac1{4n}+O(n^{-2})\right).
\end{equation}
\end{corollary}

\subsection{The two generating functions}
Multiplication by \(F_q\) shows that \eqref{eq:integer-poly} gives the reciprocal series
\begin{equation}\label{eq:reciprocal}
  1/F_q(z)=\sum_{n\ge0}c_n(q)z^n,\qquad c_n(q)=(-1)^nP_n(q)/n!.
\end{equation}
Equation~\eqref{eq:reliability-recurrence} is Gilbert's recurrence for the all-terminal reliability of
the complete graph \(K_n\) with edge failure probability \(X\).
Indeed, if \(E_n\) is its edge set and \(N_n=\binom n2\), then
\begin{equation}\label{eq:reliability-definition}
 R_n(X)=\sum_{\substack{A\subseteq E_n\\([n],A)\ {\rm connected}}}
                  (1-X)^{|A|}X^{N_n-|A|}.
\end{equation}
Conditioning on the component of a fixed vertex gives
\eqref{eq:reliability-recurrence} \cite{Gilbert1959}.

Give every edge weight \(X-1\). The total weight of all graphs on \(n\)
labelled vertices is \(X^{N_n}\), and the total for connected graphs is
\(L_n(X)=X^{N_n}R_n(X^{-1})\). Decomposition into connected components
gives the formal identity \(\log F_X(z)=\sum_{n\ge1}L_n(X)z^n/n!\)
\cite{Gilbert1959,ScottSokal2009}. Differentiation gives
\begin{equation}\label{eq:reliability-log-derivative}
      \frac{F_q'(z)}{F_q(z)}
       =\sum_{n\ge1}d_n(q)z^{n-1},\qquad d_n(q)=\frac{L_n(q)}{(n-1)!}.
\end{equation}
Reversing the coefficients of \(R_n\) preserves their sum of squares.
Thus Parseval's identity, with \(q=\e^{i\theta}\) and measure
\(d\theta/(2\pi)\), gives
\begin{equation}\label{eq:graph-moments}
 I_n:=\int|c_n(q)|^2=\frac{S_n}{(n!)^2},\qquad
 J_n:=\int|d_n(q)|^2=\frac{M_n}{((n-1)!)^2}.
\end{equation}

\subsection{The contribution of the two minimizing phases}

\begin{lemma}\label{lem:one-small-zero}
For \(|q|\le1\), the function \(F_q\) has at most one zero in \(\D\). A zero \(a\in\D\) is simple and is the only zero in \(|z|\le2-|a|\).
\end{lemma}
\begin{proof}
The Jensen--Parseval argument in \cite[Lemma~6]{Evidence2026} counts zeros in \(|z|\le\pi/4\) when \(|q|=1\). Apply it to two zeros \(a,b\) of \(F_q\) in \(|z|<2\), counted with multiplicity. For \(\max(|a|,|b|)<R<2\) with no zero on the circle, Jensen's formula and concavity of the logarithm give
\[
 \log\frac{R^2}{|ab|}
 \le \frac{1}{2\pi}\int_0^{2\pi}\log|F_q(R\e^{it})|\,dt
 \le \frac12\log\!\left(\frac1{2\pi}\int_0^{2\pi}|F_q(R\e^{it})|^2\,dt\right),
\]
where Parseval bounds the last integral mean by \(\sum_{k\ge0}4^k/(k!)^2\). The terms from \(k=2\) onward have successive ratio at most \(4/9\), so the sum is at most \(5+4/(1-4/9)<16\). Letting \(R\uparrow2\) gives \(|ab|>1\). For \(|a|<1\) and \(|b|\le2-|a|\), however, \(|ab|\le |a|(2-|a|)<1\). This also excludes a repeated zero at \(a\).
\end{proof}

\begin{proof}[Proof of Corollary~\ref{cor:integer}]
By Corollary~\ref{cor:minimizers}, only \(q_*=\e^{i\theta_*}\) and
its conjugate minimize the zero modulus. Write \(r=|a_*|\) and let
\(a(\theta)\) denote the zero through \(a_*\). It is simple, and the
angular derivatives of the defining series converge uniformly on
bounded sets. Hence \(a(\theta)\) is smooth. We shall use
\begin{equation}\label{eq:curvature-integer}
 \phi(\theta)=\log(|a(\theta)|/r),
 \qquad \phi(\theta_*)=\phi'(\theta_*)=0,\quad \phi''(\theta_*)>0 .
\end{equation}
To verify the curvature, put \(h=\theta-\theta_*\) and
\(q=q_*\e^{ih}\). For sufficiently small \(|h|\le0.0005\),
write \(x=y+\alpha v\) as in \eqref{eq:contactcoercivity}. Applied
at \((q,q)\), that estimate gives
\(x^*E(q,q)x\ge 5\cdot10^{-5}(\|y\|^2+2|\alpha|^2 h^2)
\ge c_0 h^2\|x\|^2\) for a fixed \(c_0>0\).
Take \(x\) to be the eigenfunction \(F_q(a(\theta)z)\).
Since \(A(q)x=(r/a(\theta))x\),
\[
 4\phi(\theta)\ge 1-\e^{-4\phi(\theta)}
   =\frac{x^*E(q,q)x}{x^*Px}\ge\frac{c_0}{\|P\|}\,h^2 .
\]
Division by \(h^2\) and passage to the limit give \eqref{eq:curvature-integer}.
Conjugation gives the same curvature at the other phase.

Choose small disjoint arcs about the two phases and numbers
\(r<\rho<R<1\) such that \(|a(\theta)|\le\rho\) there.
By Lemma~\ref{lem:one-small-zero}, subtraction of the simple pole and
Cauchy's estimate on \(|z|=R\) give, uniformly on the arcs,
\begin{equation}\label{eq:residue-integer}
 c_n(q)=-\frac{a(\theta)^{-n}}{a(\theta)F_q'(a(\theta))}+O(R^{-n}),
 \qquad d_n(q)=-a(\theta)^{-n}+O(R^{-n}).
\end{equation}
By compactness, there is a common zero-free closed disk of radius
\(R_1>r\) for the remaining phases. There both coefficients are
\(O(R_1^{-n})\).

It follows that each moment equals the integral of
\(r^{-2n}\e^{-2n\phi(\theta)}H(\theta)\,d\theta\) over the two arcs,
up to \(O(r^{-2n}\gamma^n)\) for some \(\gamma<1\). For \(I_n\) the
weight is \(H=|a(\theta)F_q'(a(\theta))|^{-2}/(2\pi)\).
For \(J_n\) it is \(H=1/(2\pi)\).
Near either minimum \(\theta_0\), the coordinate
\(u=\operatorname{sgn}(\theta-\theta_0)\sqrt{2\phi(\theta)}\)
is smooth and has nonzero derivative. On a small symmetric interval
in \(u\) each integral has the form
\(\int_{-b}^b\e^{-nu^2}G(u)\,du\), where \(G(0)>0\) and \(G\) is
smooth. The integrals outside these intervals are exponentially small.
In the Taylor expansion of \(G\) through degree three the odd terms
integrate to zero, and the integrated remainder is \(O(n^{-5/2})\).
Thus, for \(T_n=I_n\) and for \(T_n=J_n\),
\begin{equation}\label{eq:moment-asymptotic}
 T_n=K r^{-2n}n^{-1/2}(1+\beta/n+O(n^{-2}))
\end{equation}
with its own constants \(K>0,\beta\in\R\). Taking
\(\sqrt{T_n/T_{n+1}}\) and using \(r=W\) proves \eqref{eq:integer-rate}.
The ratio of the two leading amplitudes also gives
\begin{equation}\label{eq:moment-link}
             \lim_{n\to\infty}\frac{n^2M_n}{S_n}
                     =|a_*F_{q_*}'(a_*)|^2 .
\end{equation}
\end{proof}

There is also a proof of convergence to \(W_0\) that uses only
positive moments. Choose \(W_0<\rho_0<\rho<R<1\) and integrate over
the phases with a zero \(a(q)\) of modulus at most \(\rho\).
The residue calculation expresses each of \(I_n,J_n\) as a positive
weighted moment of \(|a(q)|^{-2}\) on this set, with error
\(O(W_0^{-n}R^{-n}+R^{-2n}+\rho_0^{-2n})\). A neighborhood of a minimizing phase makes the main term
at least \(c\rho_1^{-2n}\) for
\(W_0<\rho_1<\min(\rho_0,\sqrt{W_0R})\).
Thus the relative error decays exponentially. By log-convexity and
the root test, the ratio of a positive moment of degree \(n+1\) to
one of degree \(n\) tends to the essential supremum \(W_0^{-2}\).
This proves the limits even in the absence of a curvature bound.

The first entries of the integer sequences are
\[
\begin{aligned}
 (S_0,\ldots,S_6)&=(1,1,5,73,1973,84201,5212445),\\
 (M_1,\ldots,M_6)&=(1,2,14,206,5602,240062).
\end{aligned}
\]
Listings~3 and~4 in \cite{Trung} compute these integers. Multiplying
\(w_n\) or \(g_n\) by \(4n/(4n+1)\) gives \(W+O(n^{-2})\) by
\eqref{eq:integer-rate}. The tables in the same supplement, under
``Moment-sequence approximations,'' give both corrected sequences.

\section{The maximum of the reliability polynomial}\label{sec:reliability}

\subsection{An explicit maximum-modulus bound}\label{sec:graph-max}
Set
\[
 \Lambda_n=\frac{\max_{|q|=1}|R_n(q)|}{(n-1)!}\qquad(n\ge2).
\]
\begin{proposition}\label{prop:graph-max}
For every $n\ge2$,
\begin{equation}\label{eq:max-bound}
 |\Lambda_n-W_0^{-n}|\le\frac{\e n}{n-1}.
\end{equation}
For $n\ge16$,
\begin{equation}\label{eq:max-sharp}
 |\Lambda_n-W_0^{-n}|\le3(20/23)^{n-1}.
\end{equation}
For \(n\ge64\),
\[
 |\Lambda_n-W_0^{-n}|\le3(5/6)^{n-1}.
\]
Consequently
\begin{equation}\label{eq:max-limit}
 W_0=\lim_{n\to\infty}\Lambda_n^{-1/n},\qquad
 \Lambda_n^{-1/n}-W_0=O\left(\frac{(5W_0/6)^n}{n}\right).
\end{equation}
\end{proposition}
\begin{proof}[Proof of Proposition~\ref{prop:graph-max}]
For \(q\in\T\), let \((\alpha_j)\) list the zeros of \(F_q\) with
multiplicity. The bounds \(|F_q(z)|\le\e^{|z|}\) and
\(F_q(0)=F_q'(0)=1\) give the Hadamard factorization
\[
 F_q(z)=\e^z\prod_j(1-z/\alpha_j)\e^{z/\alpha_j}.
\]
Its logarithmic derivative gives the power sum recorded by Sokal
for \(|q|=1\) and \(n\ge2\) \cite[p.~5]{Sokal2011}, namely
\begin{equation}\label{eq:graph-power-sums}
 d_n(q)=-\sum_j\alpha_j^{-n}.
\end{equation}
The sum is zero if \(F_q\) has no zeros. Let \(N_q(t)\) count its
zeros in \(|z|\le t\) with multiplicity. Jensen's formula at radius
\(\e t\) gives \(N_q(t)\le\e t\) \cite{Boas1954}. For \(s>0\),
\begin{equation}\label{eq:power-tail}
 \sum_{|\alpha_j|\ge s}|\alpha_j|^{-n}
 \le n\int_s^\infty N_q(t)t^{-n-1}\,dt
 \le\frac{\e n}{n-1}s^{1-n}.
\end{equation}
By Lemma~\ref{lem:one-small-zero}, at most one summand comes from
\(|\alpha_j|<1\). Its modulus is at most \(W_0^{-n}\), with equality
at a minimizing phase. The remaining sum has modulus at most
\(\e n/(n-1)\) by \eqref{eq:power-tail}. The triangle inequality
at every phase and its reverse at a minimizing phase give
\eqref{eq:max-bound}, since \(\Lambda_n=\max_{q\in\T}|d_n(q)|\).

For \(n\ge16\), the factor \(\e n/(n-1)\) is less than \(3\).
Choose \(W_0<\rho<1\) and put \(s=2-\rho\). If \(F_q\) has a zero
\(a\) in \(|z|\le\rho\), Lemma~\ref{lem:one-small-zero} shows that every
other zero lies outside \(|z|\le s\). Hence
\(|d_n(q)+a^{-n}|\le3s^{1-n}\). This includes the minimizing phases.
For the remaining phases, \eqref{eq:power-tail} gives
\(|d_n(q)|\le3\rho^{1-n}\). When \(3\rho(W_0/\rho)^n<1\), the latter
bound is less than \(W_0^{-n}\), and we obtain
\[
 |\Lambda_n-W_0^{-n}|\le3s^{1-n}.
\]

With \(\rho=17/20\) and \(n\ge16\), the condition follows from
\(W_0\le\pi/4<4/5\) and \((51/20)(16/17)^{16}<1\). This yields
\eqref{eq:max-sharp}. With \(\rho=4/5\) and \(n\ge64\), use
\(W_0\le\pi/4<11/14\) and \((12/5)(55/56)^{64}<1\).
The first three terms of the binomial expansion of \((1+1/55)^{64}\)
suffice for the latter inequality. Here \(s=6/5\). Taking inverse
\(n\)th roots gives \eqref{eq:max-limit}.
\end{proof}

Set $\varepsilon_n=3(20/23)^{n-1}$ for $n\ge16$. If $\Lambda_n>\varepsilon_n$, then
\begin{equation}\label{eq:max-enclosure}
 (\Lambda_n+\varepsilon_n)^{-1/n}\le W_0\le(\Lambda_n-\varepsilon_n)^{-1/n}.
\end{equation}
This enclosure uses only a polynomial maximum.

\paragraph{Computing the enclosure.}
Write \(R_n(X)=\sum_j r_jX^j\), \(d=\deg R_n\) and
\(A=\sum_j|r_j|\). Choose \(j_0\in\mathbb Z\) and put
\(p(\theta)=\e^{-ij_0\theta}R_n(\e^{i\theta})/A\) and
\(J_2=\sum_j |r_j|(j-j_0)^2\). Cauchy--Schwarz gives
\[
 \left|\frac{d^2}{d\theta^2}|p(\theta)|^2\right|
 \le 4J_2/A.
\]
Use the charts $q=\pm(1+it)/(1-it)$, $0\le t\le1$, and complex conjugation to cover $\T$. For a chart interval $[a,b]$, its angular length is at most $2(b-a)$. If $u_a,u_b$ are upper bounds for $|R_n(q)/A|^2$ at its endpoints, linear interpolation gives the upper bound
\begin{equation}\label{eq:max-interpolation}
 \max(u_a,u_b)+2(J_2/A)(b-a)^2
\end{equation}
throughout the interval. At each stage bisect an interval attaining
the largest upper bound. The largest lower bound at an endpoint and
the largest remaining interval bound enclose the squared maximum.

The program \texttt{reliability\_maximum.py}
(Listing~5 in \cite{Trung}) evaluates the
polynomial by Horner's rule on the grid of step \(1/\sigma\), where
\(\sigma=2^{160}\). It rounds down each real and imaginary part of the
chart value, each normalized coefficient and each result of a Horner
operation. An exact normalized Horner tail has modulus at most one.
An error of modulus at most \(e\) before a step therefore gives an
error of at most \((1+2/\sigma)e+5/\sigma\) after it. Since
\(\sigma\ge10(d+1)\), the error at the end is less than
\(10(d+1)/\sigma\). Rounding the squared modulus down gives an error
at most \((32(d+1)+2)/\sigma\). The program rounds the interval term
in \eqref{eq:max-interpolation} up and bounds square roots and inverse
\(n\)th roots by integer comparisons.

Table~\ref{tab:max-computation} gives the enclosures for $W_0$ obtained from \eqref{eq:max-sharp}. At \(n=160\) its width is \(10^{-30}\), and the interval is contained in the
interval for \(|a_*|\) in Lemma~\ref{lem:root}.

\begin{table}[htbp]
\centering\small
\setlength{\tabcolsep}{3pt}
\caption{Outward-rounded bounds for $W_0$ from the polynomial maximum.}\label{tab:max-computation}
\begin{tabular}{rrll}\toprule
$n$ & Samples & Endpoint & Certified value\\\midrule
20 & 40 & Lower & 0.737732287088606367439892510300\\
 & & Upper & 0.737768504389580514826036377495\\
\addlinespace[2pt]
80 & 114 & Lower & 0.737750757478224320080116092522\\
 & & Upper & 0.737750757478224344537071956476\\
\addlinespace[2pt]
160 & 197 & Lower & 0.737750757478224332473317910373\\
 & & Upper & 0.737750757478224332473317910374\\
\bottomrule
\end{tabular}
\end{table}

\subsection{The second zero and the rate of the maximum-modulus formula}
\label{sec:secondzero}

\begin{proposition}\label{prop:secondzero}
Let \(m=W_0=|a_*|\), and take the minimizing phase \(q_*\) in the
upper half-plane. Exactly two zeros of \(F_{q_*}\) lie in \(|z|\le5/2\).
Both are simple, and the second, \(\beta_*\), satisfies
\[
 \bigl|\beta_*-(1.353137978266+1.156611467040\,i)\bigr|<10^{-12}.
\]
Put \(\zeta=a_*/\beta_*\) and \(\sigma=|\zeta|\), so
\(0.41444<\sigma<0.41445\). Then the maximum in
Proposition~\ref{prop:graph-max} satisfies
\begin{equation}\label{eq:secondzero-sharp}
 n\log\frac{\Lambda_n^{-1/n}}{m}
       =-\operatorname{Re}(\zeta^n)+O\bigl((2m/5)^n\bigr),\qquad
 \limsup_{n\to\infty}\frac{n}{\sigma^n}
             \left|\log\frac{\Lambda_n^{-1/n}}{m}\right|=1 .
\end{equation}
\end{proposition}

\begin{proof}
Let \(c=1.353137978266+1.156611467040\,i\) and \(h=10^{-12}\).
On the parameter box of Lemma~\ref{lem:root}, the interval arithmetic in
Listing~8 in \cite{Trung} gives
\[
 |F_q(c)|+4h^2<|F_q'(c)|h,\qquad |F_q'(z)|>2.82\quad (|z-c|\le h).
\]
Since \(|c|+h<2\), the defining series gives \(|F_q''(z)|\le \exp(2)<8\)
there. Comparison with \(F_q'(c)(z-c)\) on \(|z-c|=h\) gives one
zero, counted with multiplicity.

For the larger count, take the positively oriented boundary of
\([-5/2,5/2]^2\). On each segment, Listing~8 encloses the Taylor terms
of degrees \(0\) through \(79\) and bounds the tail by
\(R^{80}/(80!(1-R/81))\), where \(R\) bounds \(|z|\) on the segment.
At most five bisections along any branch give 26 segments whose image
rectangles all exclude zero. Join the midpoints of the enclosures at
successive vertices. Each segment rectangle contains the corresponding
two midpoints, so this polygon is homotopic to the image of the
boundary in \(\mathbb C\setminus\{0\}\). Its signed crossings of the
positive real axis give winding number \(2\). The argument principle
therefore counts two zeros in the square. The zero \(a_*\) and the
entire disk about \(c\) lie in \(|z|<5/2\) and account for both.
Their enclosures also give the bounds on \(\sigma\).

Write \(q=e^{i\theta}\), \(q_*=e^{i\theta_*}\), and let \(a(\theta)\)
and \(\beta(\theta)\) be the local zero branches through \(a_*\)
and \(\beta_*\). They are smooth in the real variable \(\theta\) by
simplicity and termwise differentiation. The circle \(|z|=5/2\)
remains free of zeros on a small closed arc about \(q_*\). Subtract
\(z/(z-a(\theta))+z/(z-\beta(\theta))\) from \(zF'_q(z)/F_q(z)\).
Cauchy's estimate for the remainder and its angular derivative gives
\[
 d_n(q)=-a(\theta)^{-n}-\beta(\theta)^{-n}+E_n(\theta),\qquad
 |E_n(\theta)|+|E_n'(\theta)|=O((5/2)^{-n}).
\]
Shrink the arc so that both \(|a/\beta|\) and \(2|a|/5\) are less
than \(1/2\). Thus
\(\log |d_n(q)|=-n\log |a(\theta)|+L_n(\theta)\), where
\(L_n=\log|1+(a/\beta)^n-a^n E_n|\) satisfies
\(|L_n'|=O(n2^{-n})\) uniformly there.

By Corollary~\ref{cor:minimizers}, on the compact complement of this
arc and its conjugate there is a common zero-free disk of radius
\(s>m\). Cauchy's estimate gives \(d_n=O(s^{-n})\) there, whereas
\(|d_n(q_*)|\sim m^{-n}\). Conjugation therefore permits us to take
a maximizing angle \(\theta_n\) in the interior of the first arc
for all large \(n\). By \eqref{eq:curvature-integer},
\((\log|a|)'(\theta_*)=0\) and \((\log|a|)''\) is bounded below by a
positive constant on a sufficiently short arc. Stationarity at
\(\theta_n\) and the bound on \(L_n'\) give
\(|\theta_n-\theta_*|=O(2^{-n})\). Taylor's formula for
\(\log|a|\), and the mean value bound for \(L_n\), now show that
\(\log\Lambda_n-\log|d_n(q_*)|=O(n4^{-n})\).

At \(\theta_*\), expansion of the logarithm gives
\(L_n=\operatorname{Re}(\zeta^n)+O(\sigma^{2n}+(2m/5)^n)\).
Now \(\max\{1/4,\sigma^2\}<2m/5<\sigma\), which proves the first
formula in \eqref{eq:secondzero-sharp}. The powers of the unit complex
number \(\zeta/\sigma\) approach \(1\) along an infinite subsequence.
Taking the limsup proves the second formula.
\end{proof}

\subsection{The innermost reliability zeros}\label{sec:graph-zeros}
As a conditional observation, let \(h_n=\min\{|q|:R_n(q)=0\}\) for
\(n\ge2\). If the limit stated in Theorem~8 of the unrefereed
manuscript \cite{Evidence2026} holds, namely
\begin{equation}\label{eq:external-radius}
 -n\log h_n-2\log n\longrightarrow-2(1+\log W_0),
\end{equation}
then Theorem~\ref{thm:main} gives
\begin{equation}\label{eq:graph-zero-limit}
 W=\frac1{\e}\lim_{n\to\infty}n h_n^{n/2}.
\end{equation}
Equivalently, $h_n=1-[2\log n-2(1+\log W)+o(1)]/n$.
The proof of Theorem~\ref{thm:main} does not use this external limit.

\appendix
\section{Exact arithmetic and certificate data}\label{sec:repro}
The two programs that check Theorem~\ref{thm:certificate} use the
same rational input matrix and analytic bounds. The first carries
out the tests in Table~\ref{tab:map} with exact integer and rational
arithmetic. The second uses a separate interval library. For background
on verified computation, see Rump \cite{Rump2010}.

\subsection{Exact input matrix}\label{sec:seed}
A numerical search produced the trial matrix in \eqref{eq:P0}.
The verifier reads the integer matrix \(P_{\rm num}=10^{16}P_{12}\).
Listing~1 in \cite{Trung} includes all its entries as a literal array;
no separate matrix file is needed to run that verifier.

\subsection{Outward rounding on a fixed integer grid}
Fix \(S=10^{40}\). The integer pair \(L,H\) represents the interval
\([L/S,H/S]\), so a rational input \(x\) has endpoints
\(\lfloor Sx\rfloor,\lceil Sx\rceil\) on the integer grid. Addition
and subtraction are exact. For multiplication and division the
verifier rounds the least and greatest of the four endpoint values
outwards. Division requires a denominator interval excluding zero.
Integer square roots with outward rounding enclose square roots.
When an interval contains zero, the verifier uses zero as the lower
bound for its square or absolute value.

The verifier applies these rules to the real and imaginary parts
separately. For division by \(c+id\), it uses the conjugate and a
positive lower bound for \(c^2+d^2\). The acceptance tests use the
exact bounds from which the displayed decimals are obtained.

\subsection{Exact Hermitian positivity by fraction-free elimination}
\label{sec:bareiss}
To prove \(H\succ\gamma\id\) for a rational Hermitian matrix \(H\),
clear denominators in \(H-\gamma\id\) using a positive integer
multiplier. Sylvester's criterion requires each leading principal
minor of the resulting Gaussian integer matrix to be positive.
The verifier computes these minors by Bareiss elimination
\cite{Bareiss1968}. At step \(k\) it sets

\begin{equation}\label{eq:bareiss}
 M^{\rm new}_{ij}=\frac{p_kM_{ij}-M_{ik}M_{kj}}{p_{k-1}},\qquad i,j>k,
\end{equation}
where \(p_k=M_{kk}\) at step \(k\) and \(p_0=1\). The identity for
bordered minors gives exact division and identifies \(p_k\) with the
\(k\)th leading principal minor whenever the preceding pivots are
nonzero. The verifier requires every pivot to be real and positive.
It checks divisibility by the preceding pivot for both the real
and the imaginary part of every numerator.

\subsection{Tests in the verifier}
The inputs to \texttt{certificate.py} are the rational center in
\eqref{eq:center}, the array \texttt{Pnum}, and the constants
\(s,h,c,N,m\). Table~\ref{tab:map} gives the routines and acceptance
conditions.

\begin{table}[htbp]
 \centering\small
 \caption{Tests in \texttt{certificate.py}.}\label{tab:map}
 \begin{tabularx}{\linewidth}{@{}>{\raggedright\arraybackslash}p{.36\linewidth}>{\raggedright\arraybackslash}X@{}}\toprule
 Mathematical requirement & Code and acceptance condition\\\midrule
 Stationary pair (Lemma~\ref{lem:root}) & \texttt{root\_eval}, \texttt{res}, \texttt{contraction}\newline tail and contraction tests \eqref{eq:contraction}\\
 Coercivity of $P$ (Lemma~\ref{lem:lifting}) & \texttt{Pnum}, \texttt{positive}, \texttt{inv2}, \texttt{MM}, \texttt{SS}\newline positive pivots and determinants\\
 Envelope \eqref{eq:Kbound} & \texttt{X}, \texttt{Y}, \texttt{Mi}, \texttt{Si}, \texttt{w}\newline inequalities \eqref{eq:envelopeinputs}\\
 Tail and derivatives & \texttt{cols}, \texttt{wtail}, \texttt{err}, \texttt{EF}, \texttt{tail\_sum}, \texttt{cross}, \texttt{tailblock}\newline \eqref{eq:tailpositive} and \eqref{eq:derivative-norms}\\
 Local positivity & \texttt{Hmat}, \texttt{RR}, \texttt{Dnorm}, \texttt{Vnorm}, \texttt{Snorm}\newline \eqref{eq:contactmargin}, \eqref{eq:localvariation}\\
 Global positivity & \texttt{vertex}, \texttt{positive}, \texttt{local}, \texttt{loss}\newline \eqref{eq:accept} and empty subdivision work list\\\bottomrule
 \end{tabularx}
\end{table}
All four subdivision lists must be empty when the verifier terminates.

\subsection{A second check of the certificate}\label{sec:secondcheck}
Listing~2 in \cite{Trung} computes a
second enclosure of the left eigenfunctional by backward recurrence.

Let $b_j=\ell_j/\ell_1$. The relation $\ell B_0=\ell$ and the sparse matrix \eqref{eq:A} give
\begin{equation}\label{eq:backward}
 b_j=-a_*s^{1-j}+\frac{a_*s q_*^j}{j+1}b_{j+1},\qquad b_1=1.
\end{equation}
The recurrence for \(\ell\) implies that \(\ell_1=0\) would force
the entire row to vanish. Thus division by \(\ell_1\) is valid.
Iterating \eqref{eq:backward} and using boundedness of \(\ell\) gives
\[
 |b_j|\le Rs^{1-j}\sum_{k\ge0}\left(\frac R{j+1}\right)^k
 \le 1.2s^{1-j},\qquad R=0.738.
\]
Start with the resulting interval for $b_{N+3}$, iterate backwards, and divide the resulting row by $b(v)$. This gives a second enclosure of the functional in Lemma~\ref{lem:left}.

The second verifier tests the rectangles by exact integer congruences.
It accepted 3860 interpolation rectangles and 31 contact rectangles
at 4328 vertices. The commands for both runs are given in
``Reproducing the runs'' in \cite{Trung}.

\section*{AI use declaration}
ChatGPT assisted with the construction of the
quadratic norm, the analysis of the coefficient formulas, the verification
programs, and the preparation and revision of the manuscript.

\end{document}